\documentclass[11pt,a4paper]{article}
\usepackage[margin=22mm]{geometry}
\usepackage{amsmath,amssymb,amsthm,graphicx,booktabs,placeins}
\usepackage[colorlinks=true,allcolors=blue]{hyperref}
\newtheorem{theorem}{Theorem}
\newtheorem{proposition}{Proposition}
\newtheorem{lemma}{Lemma}
\newtheorem{corollary}{Corollary}
\newcommand{\one}{\mathbf{1}}
\newcommand{\R}{\mathbb R}
\newcommand{\K}{\mathcal K_A}
\newcommand{\ind}{\mathbf 1}
\newcommand{\Pp}{\mathbb P}
\newcommand{\Ee}{\mathbb E}
\title{\bfseries Joint Tail Index Estimation and Extreme Quantile Surfaces under Multivariate Random Right Censoring}
\author{Abdelhakim Necir\\Laboratory of Applied Mathematics, University of Biskra, Algeria\\\href{https://orcid.org/0009-0007-3897-6382}{ORCID: 0009-0007-3897-6382}}
\date{Preprint --- 20 December 2026}
\begin{document}
\maketitle
\begin{abstract}
We study a common homogeneity exponent of a multivariate upper-orthant tail under independent componentwise random right censoring. Directional censored Pareto scores admit joint Gaussian limits driven by a single marked tail measure for every fixed radial uncensoring probability in $(0,1)$. We derive their second-order bias, a feasible variance-optimal linear combination, and asymptotic equivalence of risk-set-trimmed and untrimmed scores. Combining this inference with directional Nelson--Aalen survival estimates yields extreme upper-orthant return surfaces. The radial level and normalized angular shape have different convergence rates: the extrapolation logarithm magnifies the common index error in the former but cancels exactly in the latter. We obtain joint Gaussian limits and multiplier bands on a compact sector. Paired experiments in three censoring regimes compare pooled, diagonal and trimmed methods; an exploratory analysis of Hurricane Ian reported damage amounts illustrates the interpretation and limitations of model-based extrapolation.
\end{abstract}
\section{Introduction}
The joint exceedance probability of several losses may be obscured by componentwise policy limits. A natural risk measure is the upper-orthant return surface, namely the family of vectors of thresholds that share a prescribed small joint exceedance probability. Estimating its absolute level and its relative angular shape are distinct statistical tasks. Under homogeneous joint-tail regular variation the same scalar exponent governs every fixed ray, even when the marginal tail indices differ. Our aim is to exploit this common parameter and to characterize the joint uncertainty of both geometric components under independent censoring vectors.

\paragraph{Relation to existing work.}
Ledford and Tawn \cite{lt96,lt97} characterize residual joint-tail dependence for uncensored, standardized margins. Wadsworth and Tawn \cite{wt} allow components to grow at different rates, and Murphy-Barltrop et al.\ \cite{mwe} develop extremal bivariate return-curve estimation and uncertainty assessment. Our rays have fixed coordinate ratios and we address componentwise random right censoring, rather than proposing a new uncensored tail-dependence model. On unit Pareto margins the bivariate diagonal exponent corresponds to the reciprocal residual dependence coefficient.

In dimension one, the adapted Hill estimator of Einmahl, Fils-Villetard and Guillou (EFG) \cite{efg} already permits all fixed positive uncensoring fractions. Our untrimmed directional score reduces exactly to its reciprocal at a deterministic threshold; neither this scalar estimator nor the full censoring range alone is new. Brahimi, Meraghni and Necir \cite{bmn15} developed an empirical-process approach to Gaussian approximation of the adapted Hill estimator. The Kaplan--Meier integral estimators of Worms and Worms \cite{ww}, and the Nelson--Aalen approach of Meraghni, Necir and Soltane (MNS) \cite{mns}, provide important alternative constructions; their classical unweighted Gaussian integral results concern weak censoring. Beirlant et al.\ \cite{bww} accommodate stronger censoring through Box--Cox damping, Bladt et al.\ \cite{bab} develop trimmed censored tail estimators, and Necir et al.\ \cite{ngm} propose weighted and truncated univariate procedures. We instead use scores indexed by several dependent directions, with an observable upper risk-set cutoff; no Box--Cox transformation is required. We do not assert superior scalar efficiency merely because of trimming.

Daouia, Padoan and Stupfler \cite{dps} establish optimal pooling of dependent Hill and Weissman estimators without random censoring. Optimal linear weighting itself is standard. The new ingredients considered here are the common joint-tail parameter (not a common marginal index), the covariance induced by the same \emph{marked} multivariate observations, the risk-controlled score process, and the separation of two quantile-surface rates. We compare the pooled estimate with the full, untrimmed directional EFG benchmark.

Bladt \cite{bladt} provides the exact directional reduction and functional limit theory for multivariate joint-tail probability estimation. The reduction is not our invention. In the companion manuscript \cite{companion}, we establish weighted directional tail product-limit limits, risk-set localization and Gaussian multipliers on growing domains for all fixed radial censoring fractions. The present paper establishes its compact anchor limit independently and also establishes compact multiplier validity independently, but addresses a different inferential object: the joint homogeneity exponent and the extrapolated return surface. In particular, the normalized shape of the latter eliminates a common extrapolation logarithm. We do not claim a new directional survival estimator.

\paragraph{Contributions.} Our results address the following questions.
\begin{enumerate}
\item How can multiple directions estimate one common joint-tail exponent under $0<p_*<1$, without assuming identical marginal indices? We obtain a marked covariance formula, a second-order bias, and feasible pooling within a specified class of scores.
\item How does an observable risk cutoff affect the asymptotics? We show that an upper cutoff with a diverging but asymptotically negligible retained risk count preserves the untrimmed score limit under the stated second-order condition.
\item How does estimation of the exponent affect a joint extreme quantile surface? We prove a joint two-rate Gaussian theorem, distinguishing radial extrapolation from relative angular shape, and provide common-multiplier bands.
\end{enumerate}
The contribution is for a fixed positive uncensoring fraction, not uniform as that fraction tends to zero. Estimated marginal standardizations, efficiency bounds over all estimators, and arbitrary expanding angular sectors are outside the present theory.

\section{Observation model and joint-tail regular variation}
Let $X,C\in(0,\infty)^d$, $d\ge2$, be independent random vectors with continuous coordinate margins, with arbitrary dependence within each vector. We observe independent copies of $Z_j=X_j\wedge C_j$ and $\delta_j=\ind\{X_j\le C_j\}$. Take fixed positive coordinate scales $w_j$ and deterministic $b_n\to\infty$. For $V=X,C$ define
\[
 S_V(t;q)=\Pp(V_j>w_jtq_j,\ j=1,\ldots,d),\qquad q\in(0,\infty)^d.
\]
Assume the following joint-tail condition (R):
\begin{equation}\label{eq:R}
 \frac{S_V(t;q)}{S_V(t;\one)}\longrightarrow L_V(q)\in(0,\infty),
 \qquad L_V(2\one)<1.
\end{equation}
Factoring the ratios at $ts$ gives $L_X(sq)=s^{-\alpha}L_X(q)$ and $L_C(sq)=s^{-\beta}L_C(q)$ for $\alpha,\beta>0$ by monotonicity and multiplicativity. Write $F=L_X$, $G=L_C$, $J=FG$, $\kappa=\alpha+\beta$, $p_*=\alpha/\kappa$, and
\[
 p_n(q)=S_X(b_n;q),\quad c_n(q)=S_C(b_n;q),\quad
 a_n=p_n(\one)c_n(\one),\quad r_n=\sqrt{na_n},\quad F_n=p_n/p_n(\one).
\]
We require $a_n\to0$ and $r_n\to\infty$. Fix $A>1$ and the compact cross-section $\K=\{q\in[1,A]^d:\min_j q_j=1\}$. The diagonal is $\one$. This normalization assigns each ray in the sector a unique representative. The scalar $\alpha$ is the exponent of the joint minimum, not necessarily of any marginal. For independent Pareto coordinates with marginal exponents $\alpha_j$, $\alpha=\sum_j\alpha_j$.

For a standardized observation write
\[
 W_i(q)=\min_j\frac{Z_{ij}}{w_j b_n q_j},
 \qquad \Delta_i(q)=\max_{j\,:\, Z_{ij}/(w_jb_nq_j)=W_i(q)}\delta_{ij}.
\]
The corresponding latent event and censoring minima are independent, $W_i$ is their minimum, and $\Delta_i$ indicates which is smaller \cite{bladt}. The maximum over minimizers handles internal ties. For each fixed $q$, cross-vector ties of the two latent minima have probability zero. Put $Y_n(v;q)=\sum_i \ind\{W_i(q)\ge v\}$ and $N_n(v;q)=\sum_i\Delta_i(q)\ind\{W_i(q)\le v\}$. Let
\[
 \widetilde p_n(q)=\exp\left\{-\int_{(0,1]}\frac{dN_n(v;q)}{Y_n(v;q)}\right\},
 \qquad \widehat F_n(q)=\frac{\widetilde p_n(q)}{\widetilde p_n(\one)},\qquad
 \widehat r_n^2=Y_n(1;\one).
\]
Zero failure increments contribute zero. Risk sets include the jump time. Then $\widehat r_n/r_n\to_P1$.

Continuity of each coordinate margin implies that, almost surely, at most $d$ distinct observations can share any directional radius: each tied observation has a minimizing coordinate, and two observations sharing that coordinate would have identical coordinate values.
\subsection{Marked limit and anchor process}
Let $\nu$ be the marked tail measure of the standardized minimum vector and event marks, obtained from the product of independent latent tail measures. For each direction its radial risk and event measures satisfy
\begin{equation}\label{eq:marked}
 \nu(W(q)>v)=J(q)v^{-\kappa},\qquad
 \nu(\Delta(q)=1,W(q)\in dv)=\alpha J(q)v^{-\kappa-1}dv.
\end{equation}
The marks of \emph{different} directions need not be independent; all covariances use the same $\nu$. On compact positive index sets, normalized joint probabilities of risk indicators and marked intervals, including finite products, converge to the corresponding $\nu$ integrals (under the marked regularity assumption stated below). Indeed, on a compact radial annulus the portmanteau theorem applies to the assumed marked convergence: the discontinuities of each finite product are contained in the union of its radial boundaries and mixed-mark minimizing ties, which have zero limiting mass. For an unbounded upper radius, the angular sandwich and Potter bounds remove the upper truncation. Uniformity on compact parameter sets follows by taking convergent subsequences of parameters and applying the same continuity argument. Potter bounds and the angular sandwich give, for any $0<\eta<\kappa$ and all large $n$,
\begin{equation}\label{eq:potter}
 a_n^{-1}\Pp(W(q)>v)\le C_\eta v^{-\kappa+\eta},\qquad v\ge1,\quad q\in\K.
\end{equation}
Let $V$ be isonormal on $L^2(\nu)$ and define
\begin{equation}\label{eq:xi}
 \xi_q=\frac{p_*(1\wedge W(q))^\kappa-
 \Delta(q)W(q)^\kappa\ind\{W(q)\le1\}}{J(q)}.
\end{equation}
The uniform linearization and influence transfer in Section~\ref{sec:localization}, together with the marked regularity condition below, yield
\begin{equation}\label{eq:anchor}
 r_n\log(\widetilde p_n/p_n)\Rightarrow Z_0,
 \quad Z_0(q)=V(\xi_q),\quad
 r_n\log(\widehat F_n/F_n)\Rightarrow Z_0-Z_0(\one)
\end{equation}
in the uniform topology on $\K$. Here we impose marked regularity explicitly: the normalized marked laws converge vaguely on the joint-positive cone, and for each fixed direction the limiting measure assigns zero mass to ties of minimizing coordinates carrying different marks. The angular constants are continuous. The proof below uses this condition, rather than assuming that marginal continuity alone guarantees marked angular continuity.

\subsection{Second-order assumption}
In order to center at the common exponent and extrapolate, impose the following assumption only on the event law. There are $A_2(t)>0$, $A_2(t)\to0$, $A_2\in RV_\rho$ with $\rho<0$, and a continuous function $D$ such that
\begin{equation}\label{eq:SO}
 \frac{S_X(t;q)/S_X(t;\one)-F(q)}{A_2(t)}\to D(q)
 \quad\text{locally uniformly on }(0,\infty)^d,
 \qquad r_n A_2(b_n)\to\lambda\in[0,\infty).
\end{equation}
Exact Pareto joint tails satisfy this with $D=0$ and any suitable negative-index auxiliary function. No rate condition is imposed on the censoring tail. Write $d(q)=D(q)/F(q)$ and $\mathcal I_\ell(T)=\int_1^T v^{-\ell-1}dv$ for $\ell>0$ and $1<T\le\infty$.
\begin{lemma}\label{lem:SO}
There exists $c\in\R$ such that $d(\one)=0$ and
\[
 d(vq)-d(q)=(c+\rho d(q))\int_1^v s^{\rho-1}ds.
\]
Moreover, uniformly over $q\in\K$ and $v\ge1$,
\begin{equation}\label{eq:logbound}
 \left|\log\frac{S_X(tv;q)}{S_X(t;q)}+\alpha\log v\right|\le C A_2(t)
\end{equation}
for all sufficiently large $t$.
\end{lemma}
\noindent\textit{Proof.} See Appendix~\ref{app:lem:SO}.\par

\section{Directional scores and common-index inference}
Fix finitely many distinct directions $q_j\in\K$, $j=1,\ldots,m$, including $q_1=\one$. For $1<T\le\infty$, define the bounded-radius exposure and failure score
\[
 e_T(w)=\log^+(w\wedge T),\quad
 d_T(w,\delta)=\delta\ind\{1<w\le T\},\quad
 s_{j,T}=d_T(W(q_j),\Delta(q_j))-\alpha e_T(W(q_j)).
\]
In the data let $\widehat\alpha_j(T)$ be the ratio of the total $d_T$ to total $e_T$, setting it to an arbitrary positive value if the denominator is zero. For $T=\infty$ the reciprocal is precisely the Hill estimate divided by the uncensoring proportion on the directional excess sample. For finite $T$, observations beyond $T$ are administratively censored at $T$: they contribute their exposure up to that endpoint and no failure. The procedure does not discard their exposure.

For the adaptive version take integers $m_n\to\infty$ with $m_n/r_n^2\to0$. Let $T_{n,j}$ be the maximum of 1 and the $m_n$th largest directional radius, so the upper endpoint has at least $m_n$ observations at risk in the absence of ties. Risk inclusion at ties is natural. For every fixed $L>1$, $Y_n(L;q_j)/r_n^2\to_P J(q_j)L^{-\kappa}>0$, hence $T_{n,j}\to_P\infty$. We write $\widehat\alpha_j$ for the fixed-cutoff, untrimmed or adaptive estimate and set $T_j=\infty$ for the latter two cases. Define
\[
 e_j=J(q_j)\mathcal I_\kappa(T_j),\quad
 \phi_j=s_{j,T_j}/e_j,\quad
 \Sigma_{jk}=\nu(\phi_j\phi_k),\quad
 b_j=-[c+\rho d(q_j)]\frac{\mathcal I_{\kappa-\rho}(T_j)}{\mathcal I_\kappa(T_j)}.
\]
\begin{theorem}[Joint score limit]\label{th:score}
Under \eqref{eq:R}--\eqref{eq:SO},
\[
 r_n(\widehat{\boldsymbol\alpha}-\alpha\one_m)
 \Rightarrow L=(V(\phi_j)+\lambda b_j)_{j=1}^m.
\]
This convergence holds jointly with \eqref{eq:anchor}, using the same isonormal process $V$. In particular,
\[
 \Sigma_{jj}=\frac{\alpha\kappa}{J(q_j)(1-T_j^{-\kappa})},
 \qquad T_j^{-\kappa}=0\ \text{if }T_j=\infty.
\]
Every fixed $p_*\in(0,1)$ is allowed. Under (R) alone the score ratios are consistent (without the asserted centering rate).
\end{theorem}
\noindent\textit{Proof.} See Appendix~\ref{app:th:score}.\par

\paragraph{Remark.} Even for uncensored data, the diagonal variance is not an efficiency bound for all multivariate estimators. The upper risk cutoff is useful for restricting a fit to an observable range; the theorem establishes its first-order equivalence to the full score, not an unconditional efficiency improvement over it.

\subsection{Random reference threshold for directional scores}
The preceding theorem uses a deterministic reference scale. For implementation, let $k$ be an intermediate integer sequence, choose $b_n$ so that $na_n/k\to1$, and put $\widehat b_n=S_{n-k:n}$, where $S_i=\min_j Z_{ij}/w_j$. The following result concerns the score estimators only; it does not yet transfer the survival anchor or the surface bands.
\begin{proposition}[Random-threshold score transfer]\label{prop:randomscore}
Under the assumptions of Theorem~\ref{th:score}, for fixed directions and fixed cutoffs $1<T_j\le\infty$, or the adaptive risk endpoints defined above (with $T_j=\infty$ in the limit),
\[
 \sqrt{k}\{\widehat\alpha_j(T_j;\widehat b_n)-\widehat\alpha_j(T_j;b_n)\}\to_P0.
\]
The empirical score covariance computed at $\widehat b_n$ with normalization $k$ is consistent for $\Sigma$. Consequently the feasible variance-optimal combination has the same first-order score limit as at $b_n$, provided $\Sigma$ is positive definite.
\end{proposition}
\noindent\textit{Proof.} See Appendix~\ref{app:prop:randomscore}.\par

\subsection{Feasible pooling and cross-fitting}
Assume $\Sigma$ positive definite; repeated or degenerate directions should be removed before using the inverse. Let $\widehat a_n=\widehat r_n^2/n$. Write $\widehat e_j=\sum_i e_{T_{n,j}}(W_i(q_j))/\widehat r_n^2$, with deterministic cutoff when applicable, and
\[
 \widehat\phi_{ij}=\frac{d_{T_{n,j}}(W_i(q_j),\Delta_i(q_j))
 -\widehat\alpha_j e_{T_{n,j}}(W_i(q_j))}{\widehat e_j},\qquad
 \widehat\Sigma_{jk}=\widehat r_n^{-2}\sum_i\widehat\phi_{ij}\widehat\phi_{ik}.
\]
Use $\widehat w=(\widehat\Sigma+\zeta_n I)^{-1}\one_m/[\one_m^\top(\widehat\Sigma+\zeta_n I)^{-1}\one_m]$ for any ridge $\zeta_n\to_P0$ making the inverse well defined; exceptional samples may use the diagonal. Put $\widehat\alpha=\widehat w^\top\widehat{\boldsymbol\alpha}$. If positive, $1/\widehat\alpha$ estimates the joint radial extreme-value index; nonpositive exceptional values may be replaced by a fixed positive constant.
\begin{theorem}[Feasible variance-optimal pooling]\label{th:pool}
Under the conditions of Theorem~\ref{th:score} and positive definite $\Sigma$,
\[
 \widehat\Sigma\to_P\Sigma,\quad
 r_n(\widehat\alpha-\alpha)\Rightarrow Z_\alpha
 =V\left(\sum_j w_j^*\phi_j\right)+\lambda(w^*)^\top b,
 \quad
 w^*=\frac{\Sigma^{-1}\one_m}{\one_m^\top\Sigma^{-1}\one_m}.
\]
Its variance is $1/(\one_m^\top\Sigma^{-1}\one_m)$, the minimum among linear combinations with weights summing to one for this selected set of directions and cutoff types. A two-fold cross-fitted version with equal-sized independent halves, weights estimated on the opposite half and the two resulting pooled estimates averaged, has the same first-order limit jointly with the full-sample anchor. Use the same $b_n$ in both halves and half-sample risk counts satisfying the same rate conditions.
\end{theorem}
\noindent\textit{Proof.} See Appendix~\ref{app:th:pool}.\par

An observable direction screen requiring $Y_n(1;q_j)>m_n$ retains every fixed direction with probability tending to one. This is a finite-sample safeguard, not a theorem for an increasing number of candidate directions. Variance-optimal weights need not be nonnegative, and positivity of the pooled exponent is only asymptotic. The ridge and cross-fitting are computational safeguards; the simulation below explicitly evaluates their empirical performance.

For $J=1$ and $T=\infty$, the relative variance of the reciprocal exponent is $1/p_*$, whereas the log-anchor variance is $p_*$. For an illustrative equicorrelated covariance matrix with equal diagonal entries, the pooled-to-individual variance ratio is $\rho+(1-\rho)/m$. This example is not an assertion that the actual directional covariance is equicorrelated.
\section{Extreme quantile surfaces: two different rates}
For $\varepsilon_n\downarrow0$, define the directional radius of a joint survival contour by the generalized inverse
\[
 Q_n(q)=\inf\{t>0:S_X(t;q)\le\varepsilon_n\}.
\]
Continuity and positivity yield $S_X(Q_n(q);q)=\varepsilon_n$ for large $n$. The associated vector of thresholds is $(w_jq_jQ_n(q))_{j=1}^d$. This defines the upper-orthant return surface on the selected sector, not a marginal quantile vector or an arbitrary multivariate quantile functional. Take
\[
 h_n=\log[p_n(\one)/\varepsilon_n]\to\infty,\qquad h_n/r_n\to0.
\]
For a positive pooled exponent define the directional Weissman extrapolation and relative shape
\begin{equation}\label{eq:Q}
 \widehat Q_n(q)=b_n\left(\frac{\widetilde p_n(q)}{\varepsilon_n}\right)^{1/\widehat\alpha},
 \quad R_n(q)=\frac{Q_n(q)}{Q_n(\one)},\qquad
 \widehat R_n(q)=\frac{\widehat Q_n(q)}{\widehat Q_n(\one)}
 =\widehat F_n(q)^{1/\widehat\alpha}.
\end{equation}
The right-hand identity is exact, not an asymptotic approximation; the logarithm responsible for long extrapolation has canceled.
\begin{theorem}[Joint two-rate Gaussian limit]\label{th:quantile}
Under Theorems~\ref{th:score}--\ref{th:pool} and the conditions on $h_n$, jointly in $\ell^\infty(\K)^2$,
\begin{align}
 \frac{r_n}{h_n}\log(\widehat Q_n/Q_n)
 &\Rightarrow -\frac{Z_\alpha}{\alpha^2}\,\one_{\K},\label{eq:rateRad}\\
 r_n\log(\widehat R_n/R_n)
 &\Rightarrow \mathcal L(q)
 =\frac{Z_0(q)-Z_0(\one)+\lambda d(q)}{\alpha}
 -\frac{\log F(q)}{\alpha^2}Z_\alpha.\label{eq:rateShape}
\end{align}
Here $\one_{\K}$ is the constant function one. The same limits hold for relative errors (ratio minus one). Both are centered when $\lambda=0$. The radial fluctuation is rank one; the shape limit can retain genuinely angular variation. In particular, although both estimates use the same common index, the shape estimate converges faster by the factor $h_n$.
\end{theorem}
\noindent\textit{Proof.} See Appendix~\ref{app:th:quantile}.\par

\paragraph{Interpretation.} The asymptotic rank-one component originates from common index estimation, not from an assumption that the directions are independent. Relative shape is an invariant under multiplying all estimated radii by a common factor; in \eqref{eq:Q} the factor at the extrapolation level is exactly such a multiplier. The restriction $\rho<0$ ensures that the shape bias at the extreme target decays faster than at the reference threshold. We do not claim this rate decomposition under arbitrary slowly varying second-order errors with $\rho=0$.

\begin{proposition}[Random-threshold anchor and surface transfer]\label{prop:randomsurface}
Suppose the conditions of Theorem~\ref{th:quantile} and Proposition~\ref{prop:randomscore} hold, with $na_n/k\to1$ and the score cutoffs allowed in Proposition~\ref{prop:randomscore}. Replace $b_n$ throughout the estimators by the common order-statistic threshold $\widehat b_n$. Then the two limits in Theorem~\ref{th:quantile} remain unchanged, jointly.
\end{proposition}
\noindent\textit{Proof.} See Appendix~\ref{app:prop:randomsurface}.\par

\paragraph{Scope of the transfer.} This proposition includes the full score and the adaptive risk endpoint. It does not cover arbitrary data-driven selection of the intermediate count $k$.

\subsection{Simultaneous inference}
Use the explicit limiting influence in place of the empirical hazard integral. Put $\widehat J(q)=Y_n(1;q)/\widehat r_n^2$, let $\widehat p_*(q)$ be the fraction of uncensored observations among $W_i(q)>1$, and take a consistent positive estimator $\widehat\kappa$ of $\kappa$ (for example, the reciprocal of the ordinary Hill statistic of the diagonal observed radii). Define
\[
 \widehat\psi_i(q)=\frac{\widehat p_*(q)(W_i(q)\wedge1)^{\widehat\kappa}-\Delta_i(q)W_i(q)^{\widehat\kappa}\ind\{W_i(q)\le1\}}{\widehat J(q)}.
\]
On exceptional samples with zero denominators the procedure may be defined arbitrarily. For independent standard normal multipliers $g_i$ shared across all directions and both estimators define
\[
 Z_0^*(q)=\frac{1}{\widehat r_n}\sum_i g_i\{\widehat\psi_i(q)-n^{-1}\sum_l\widehat\psi_l(q)\},
 \quad Z_\alpha^*=\frac{1}{\widehat r_n}\sum_i g_i\sum_j\widehat w_j\widehat\phi_{ij}.
\]
For cross-fitting one may use the full-sample score and consistent weights in the second expression, since the limiting influence is the same. Use the plug-in shape and absolute log-quantile processes
\begin{align*}
 L^*(q)&=\frac{Z_0^*(q)-Z_0^*(\one)}{\widehat\alpha}
 -\frac{\log\widehat F_n(q)}{\widehat\alpha^2} Z_\alpha^*,\\
 Q^*(q)&=\frac{Z_0^*(q)}{\widehat\alpha}
 -\frac{\log(\widetilde p_n(q)/\varepsilon_n)}{\widehat\alpha^2}Z_\alpha^* .
\end{align*}
\begin{corollary}[Multiplier bands]\label{cor:bands}
Under Theorem~\ref{th:quantile} with $\lambda=0$, the conditional law of $(Q^*/\widehat h_n,L^*)$, where $\widehat h_n=\log(\widetilde p_n(\one)/\varepsilon_n)$, converges in probability to the joint law in \eqref{eq:rateRad}--\eqref{eq:rateShape}. If each limiting supremum distribution is continuous and strictly increasing at the required quantile, the conditional $(1-\zeta)$-quantiles $c_Q,c_L$ of $\|Q^*\|_\infty,\|L^*\|_\infty$ give simultaneous bands separately for the surface and shape,
\[
 \widehat Q_n(q)\exp(\pm c_Q/\widehat r_n),\qquad
 \widehat R_n(q)\exp(\pm c_L/\widehat r_n).
\]
If simulated quantiles are used, the multiplier replication count must diverge for this result. A joint coverage level can instead be calibrated from the maximum of the two suitably scaled suprema.
\end{corollary}
\noindent\textit{Proof.} See Appendix~\ref{app:cor:bands}.\par

\begin{proposition}[Random-threshold multiplier transfer]\label{prop:randommult}
Under Corollary~\ref{cor:bands} and Proposition~\ref{prop:randomsurface}, with the cutoffs allowed in Proposition~\ref{prop:randomscore}, the full-sample multiplier procedure evaluated at $\widehat b_n$, with $\widehat r_n=\sqrt{k}$, has the same joint conditional limit and separate simultaneous coverage conclusions. The exponent estimator used in the anchor influence must remain consistent at the random threshold.
\end{proposition}
\noindent\textit{Proof.} See Appendix~\ref{app:randommult}.

\section{Numerical experiments}\label{sec:sim}
\subsection{Design and model checks}
For the exact Pareto model take independent coordinates with event exponents $(0.65,0.35)$ and censoring exponents $\beta(0.2,0.8)$, where $\beta=1/3,1,3$. Then $\alpha=1$, $p_*\in\{3/4,1/2,1/4\}$, $F(q)=q_1^{-0.65}q_2^{-0.35}$, $G(q)=\prod_j q_j^{-\beta_j}$, and (R)--(SO) hold exactly with $D=0$. An explicit nonzero second-order example (also simulated below) is the survival Clayton model
\[
 S_X(t;q)=\left(t^{\alpha\theta}\sum_j q_j^{\alpha\theta}-d+1\right)^{-1/\theta},\quad \theta>0,
\]
for all arguments above 1. Then $A_2(t)=t^{-\alpha\theta}$, $\rho=-\alpha\theta$, $F(q)=(d^{-1}\sum_j q_j^{\alpha\theta})^{-1/\theta}$ and $d(q)=(d-1)(1/\sum_j q_j^{\alpha\theta}-1/d)/\theta$. Taylor expansion on compact positive sets verifies (SO), with $c=-\alpha(d-1)/d$; the condition on $b_n$ must also be imposed. The foregoing theory allows dependent event and censoring coordinates; broader simulation designs including this model remain desirable.

The experiment uses $n=8000$ and $b_n=(n/400)^{1/\kappa}$, with expected reference count 400. Generating the independent observed Pareto coordinates with exponents $\alpha_j+\beta_j$ and independent coordinate Bernoulli marks of probabilities $\alpha_j/(\alpha_j+\beta_j)$ is exactly equivalent to generating the two latent vectors. Each of the 200 replications per regime uses the same observations for five methods and the seven directions
\[
 (1,1),\ (1.25,1),\ (1,1.25),\ (1.5,1),\ (1,1.5),\ (2,1),\ (1,2).
\]
We compare diagonal-full (directional EFG benchmark), pool-full, pool-fixed ($T=4$), pool-risk (upper risk floor 15), and pool-risk-crossfit (two halves, floor 7 per half). A ridge $\operatorname{tr}(\widehat\Sigma)/(m\widehat r_n^2)$ stabilizes pooling; directions with insufficient exposure or risk are removed. Cross-fitting weights are computed on the opposite half and renormalized on usable directions there. This screen and ridge converge to their theoretical fixed-direction counterparts under the stated assumptions. The finite floors are numerical choices; the asymptotic theorem uses diverging floors. We set $\varepsilon_n=p_n(\one)/20$ for this finite-sample experiment, a fixed extrapolation factor rather than an asymptotic sequence. The exact quantile is $(F(q)/\varepsilon_n)^{1/\alpha}$. We use 500 Gaussian draws for simultaneous log bands on the seven-point grid. In the cross-fit experiment, fold-specific residual influences (scaled for the two half-sample counts) estimate the same first-order influence used in Theorem~\ref{th:pool}.

\begin{table}[!htbp]
\centering\small
\begin{tabular}{llrrrrrr}
\toprule
$p_*$ & Method & RMSE $\alpha$ & RMSE $\log Q$ & RMSE $\log R$ & CP $\alpha$ & CP $Q$ & CP $R$\\
\midrule
0.75 & Diagonal full & 0.050 & 0.150 & 0.025 & 0.980 & 0.980 & 0.920\\
 & Pool full & 0.054 & 0.165 & 0.027 & 0.955 & 0.970 & 0.940\\
 & Pool fixed & 0.054 & 0.163 & 0.027 & 0.980 & 0.975 & 0.935\\
 & Pool risk & 0.052 & 0.160 & 0.027 & 0.985 & 0.975 & 0.930\\
 & Pool risk CF & 0.051 & 0.151 & 0.026 & 0.970 & 0.965 & 0.915\\
\midrule
0.50 & Diagonal full & 0.073 & 0.213 & 0.027 & 0.945 & 0.940 & 0.960\\
 & Pool full & 0.077 & 0.241 & 0.030 & 0.905 & 0.910 & 0.945\\
 & Pool fixed & 0.079 & 0.248 & 0.030 & 0.910 & 0.940 & 0.955\\
 & Pool risk & 0.078 & 0.246 & 0.030 & 0.895 & 0.920 & 0.945\\
 & Pool risk CF & 0.076 & 0.220 & 0.029 & 0.945 & 0.940 & 0.945\\
\midrule
0.25 & Diagonal full & 0.110 & 0.318 & 0.038 & 0.930 & 0.930 & 0.945\\
 & Pool full & 0.104 & 0.339 & 0.041 & 0.915 & 0.940 & 0.930\\
 & Pool fixed & 0.105 & 0.342 & 0.042 & 0.910 & 0.950 & 0.940\\
 & Pool risk & 0.105 & 0.348 & 0.042 & 0.905 & 0.950 & 0.950\\
 & Pool risk CF & 0.107 & 0.311 & 0.038 & 0.945 & 0.955 & 0.945\\
\bottomrule
\end{tabular}
\caption{Paired simulation: RMSE for $\alpha$, root mean squared log-quantile and log-shape error over directions and replications, and empirical 95\% coverage. All 200 replications per method and regime were valid.}\label{tab:simulation}
\end{table}

Table~\ref{tab:simulation} reports paired comparisons at weak, critical and strong censoring. The relative shape errors are smaller than the absolute log-quantile errors in all configurations. The comparison does not establish uniform superiority of pooling; covariance estimation and the risk floor affect finite-sample performance. These experiments use a fixed extrapolation factor and deterministic threshold, and therefore do not directly verify the deep-extrapolation rates or the random-threshold transfer. The exact Pareto design isolates sampling variability from second-order bias. The following experiment investigates a dependent second-order model.

\subsection{Dependent Clayton model with a random threshold}
We independently generate event and censoring vectors with survival Clayton dependence parameter $\theta=0.5$ and Pareto marginal exponents $\alpha=1$ and $\beta\in\{1/3,1,3\}$, respectively. Specifically, for each vector, draw $V\sim\mathrm{Gamma}(1/\theta,1)$ and independent unit exponential variables $E_j$, and set $X_j=(1+E_j/V)^{1/(\alpha\theta)}$; use an independent copy with exponent $\beta$ for censoring. This yields the survival function displayed above. The labels $p_*=\alpha/(\alpha+\beta)$ denote limiting rather than exact finite-threshold uncensoring fractions. We use $n=8000$, the reference order statistic of rank $n-400$, 200 replications per regime, and 500 Gaussian multiplier draws. For each replicate, the target probability is $\varepsilon=S_X(\widehat b_n;\one)/20$, so the comparison concerns a random target with known exact radius
\[
 Q(q)=\left\{\frac{\varepsilon^{-\theta}+1}{\sum_j q_j^\theta}\right\}^{1/\theta}.
\]
The three methods use identical samples and the same seven directions as above. Table~\ref{tab:clayton} reports the results; all 1800 fits were valid.
\begin{table}[!htbp]
\centering\scriptsize
\begin{tabular}{llrrrrrrr}
\toprule
$p_*$ & Method & Bias $\alpha$ & RMSE $\alpha$ & RMSE $\log Q$ & RMSE $\log R$ & CP $\alpha$ & CP $Q$ & CP $R$\\
\midrule
0.75 & diagonal-full & 0.250 & 0.262 & 0.220 & 0.025 & 0.090 & 0.760 & 0.900 \\
0.75 & pool-fixed & 0.221 & 0.234 & 0.190 & 0.030 & 0.160 & 0.850 & 0.870 \\
0.75 & pool-full & 0.209 & 0.223 & 0.179 & 0.032 & 0.175 & 0.860 & 0.850 \\
0.50 & diagonal-full & 0.372 & 0.384 & 0.280 & 0.027 & 0.015 & 0.625 & 0.985 \\
0.50 & pool-fixed & 0.321 & 0.335 & 0.226 & 0.034 & 0.070 & 0.765 & 0.935 \\
0.50 & pool-full & 0.317 & 0.331 & 0.222 & 0.034 & 0.075 & 0.775 & 0.915 \\
0.25 & diagonal-full & 0.580 & 0.595 & 0.380 & 0.032 & 0.000 & 0.445 & 0.945 \\
0.25 & pool-fixed & 0.480 & 0.504 & 0.303 & 0.041 & 0.055 & 0.690 & 0.920 \\
0.25 & pool-full & 0.479 & 0.503 & 0.302 & 0.041 & 0.055 & 0.680 & 0.935 \\
\bottomrule
\end{tabular}
\caption{Clayton experiment at a random threshold: exponent bias, RMSE and empirical 95\% coverage; quantile and shape coverage are simultaneous over seven directions.}\label{tab:clayton}
\end{table}
Pooling reduces exponent and absolute log-quantile RMSE in all three configurations, but increases shape RMSE relative to the diagonal benchmark. The substantial positive exponent bias produces severe undercoverage of the uncorrected exponent intervals, especially under strong censoring. The fixed cutoff does not remove this bias. Shape coverage is substantially closer to nominal than exponent coverage, but is not uniformly nominal. These results illustrate the importance of the negligible-bias condition for centered inference; they do not establish the validity of bias correction or the deep-extrapolation limit. The random target and fixed extrapolation factor are finite-sample design choices. A threshold sensitivity study is needed before recommending a practical bias-control rule.
\subsection{Threshold sensitivity}
We repeat the Clayton experiment for $k=100,200,400$, with 200 independently generated samples per regime and threshold choice, and 500 multiplier draws. Table~\ref{tab:ksens} summarizes the unbounded pooled estimator. The target probability changes with the threshold, so quantile coverage comparisons are not comparisons at a common fixed target. The experiment is descriptive and does not justify data-driven selection of $k$.
\begin{table}[!htbp]
\centering\small
\begin{tabular}{rrrrrrrr}
\toprule
$k$ & $p_*$ & Valid & Bias & RMSE & CP $\alpha$ & CP $Q$ & CP $R$\\
\midrule
100 & 0.25 & 200 & 0.177 & 0.407 & 0.785 & 0.865 & 0.920 \\
100 & 0.50 & 200 & 0.145 & 0.243 & 0.835 & 0.920 & 0.920 \\
100 & 0.75 & 200 & 0.065 & 0.163 & 0.910 & 0.930 & 0.930 \\
200 & 0.25 & 200 & 0.373 & 0.444 & 0.490 & 0.815 & 0.915 \\
200 & 0.50 & 200 & 0.226 & 0.263 & 0.565 & 0.910 & 0.880 \\
200 & 0.75 & 200 & 0.137 & 0.179 & 0.725 & 0.915 & 0.880 \\
400 & 0.25 & 200 & 0.490 & 0.512 & 0.045 & 0.670 & 0.930 \\
400 & 0.50 & 200 & 0.322 & 0.338 & 0.080 & 0.760 & 0.870 \\
400 & 0.75 & 200 & 0.210 & 0.225 & 0.205 & 0.860 & 0.840 \\
\bottomrule
\end{tabular}
\caption{Threshold sensitivity for the unbounded pooled estimator under Clayton dependence. Coverage is conditional on valid fits.}\label{tab:ksens}
\end{table}

\FloatBarrier
\section{Exploratory application: Hurricane Ian}
We analyze the supplied OpenFEMA NFIP claims extract for Hurricane Ian. We retain records with strictly positive and nonmissing reported building and contents damage amounts and corresponding insurance coverage limits. This gives 18,009 bivariate records. Let $X$ denote the reported damage vector and $Y$ the coverage vector. We construct $Z=X\wedge Y$ and componentwise marks $\delta_j=\mathbf1_{X_j\le Y_j}$. This is constructed contractual censoring, not a reconstruction of actual net indemnities. The reported damage amounts serve as an empirical reference, not as known population tail parameters.

The four mark configurations $(1,1),(1,0),(0,1),(0,0)$ have counts 12,904, 3,054, 643 and 1,408, respectively. Coverage limits have substantial atoms, and independence of damage and coverage vectors is not established. We therefore treat the analysis as exploratory rather than as a validation of the asymptotic assumptions.

We use five directions $(1,1),(1,1.5),(1.5,1),(1,2),(2,1)$ and common monetary thresholds $u=S_{n-k:n}$ with $S=\min_j Z_j$. For a finite cutoff $T=2$, define the exposure $B_i(q)=\log^+(R_q(Z_i)/u\wedge T)$ and event count contribution $A_i(q)=\Delta_i(q)\mathbf1_{u<R_q(Z_i)\le Tu}$. The directional index estimate is $\sum_i B_i(q)/\sum_i A_i(q)$. We pool the five estimates using the empirical covariance of their ratio influences, with 20 percent diagonal shrinkage. The parental reference uses the same exposure and cutoff on $X$, with all marks equal to one. This fixed-cutoff diagnostic is distinct from the growing-cutoff asymptotics of the main theorem.
\begin{table}[!htbp]\centering\small
\begin{tabular}{rrrrr}\toprule
$k$ & $u$ (USD) & Parent diagonal & Trim-D & Trim-Pool\\\midrule
1000 & 97,820 & 0.039 & 0.079 & 0.077 \\
1250 & 86,000 & 0.163 & 0.226 & 0.225 \\
1500 & 76,943 & 0.257 & 0.358 & 0.359 \\
1750 & 70,258 & 0.337 & 0.477 & 0.481 \\
2000 & 64,000 & 0.418 & 0.613 & 0.130 \\
2500 & 55,310 & 0.523 & 0.785 & 0.266 \\
3000 & 50,000 & 0.595 & 0.882 & 0.394 \\
3500 & 44,930 & 1.689 & 1.877 & 0.217 \\
4000 & 39,904 & 1.919 & 2.048 & 0.336 \\
\bottomrule\end{tabular}
\caption{Parental and constructed-censoring estimates at common monetary thresholds.}
\end{table}
\begin{figure}[!htbp]
\centering
\begin{minipage}[t]{.49\linewidth}\centering
\includegraphics[width=\linewidth]{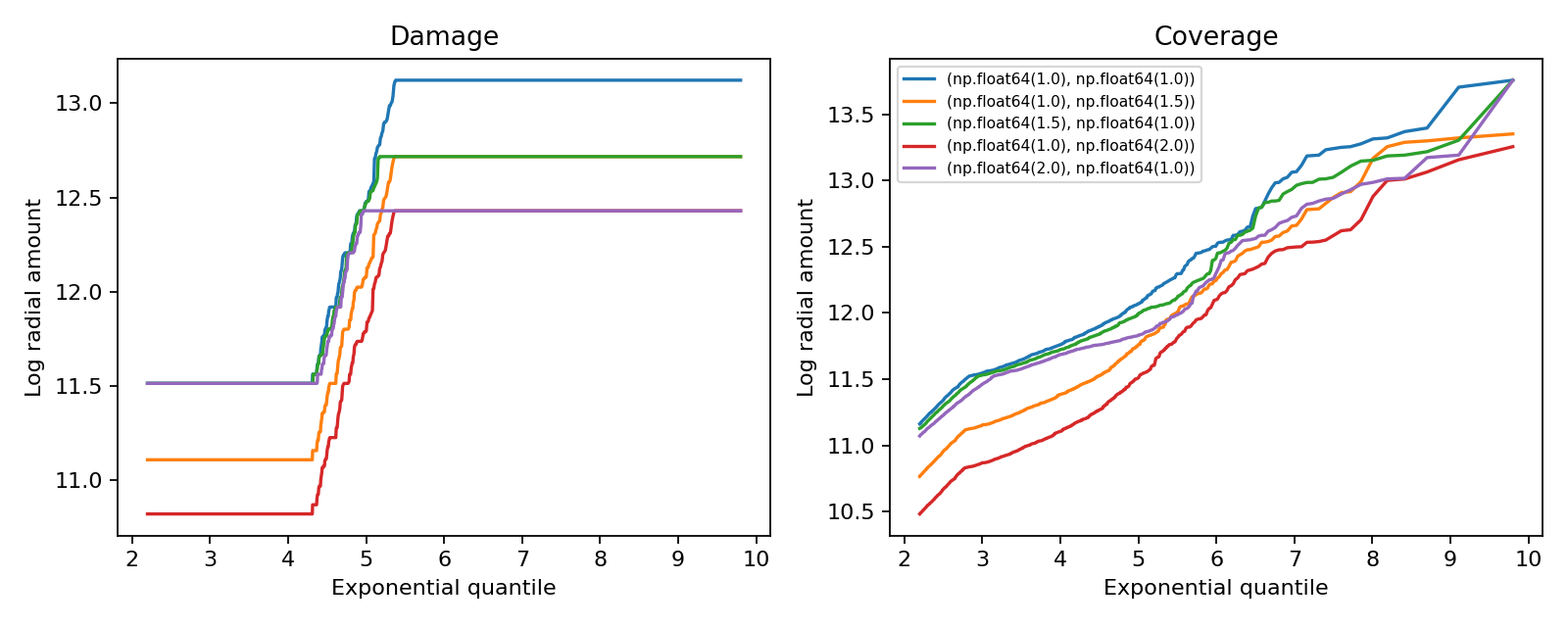}
\caption{Directional log--QQ diagnostics for reported damages and coverage limits.}\label{fig:ianqq}
\end{minipage}\hfill
\begin{minipage}[t]{.49\linewidth}\centering
\includegraphics[width=\linewidth]{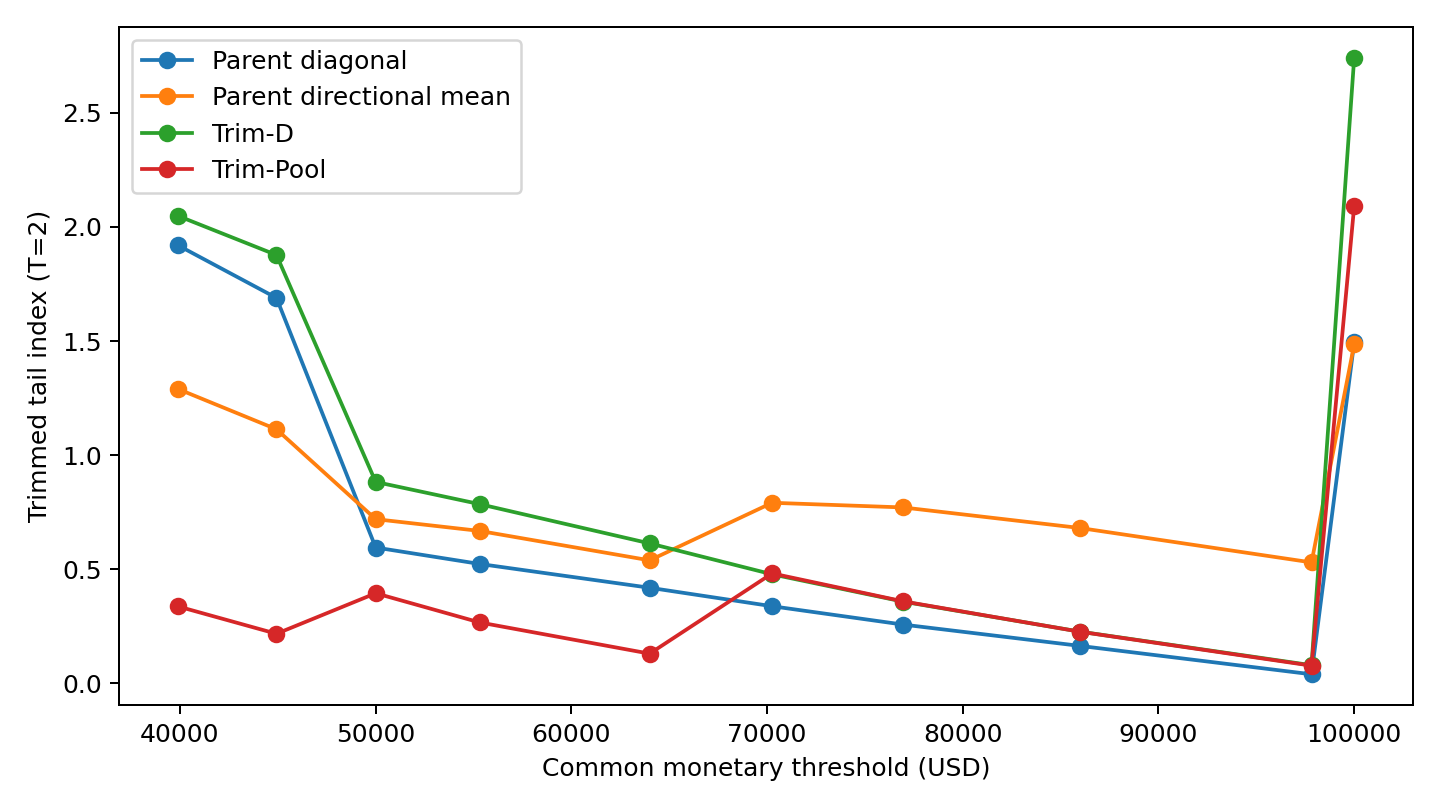}
\caption{Sensitivity of parental and censored index estimates to the common threshold.}\label{fig:ianpath}
\end{minipage}
\end{figure}
\FloatBarrier
Figures~\ref{fig:ianqq} and~\ref{fig:ianpath} display the directional diagnostics and threshold sensitivity. For $100\le k\le750$ the examined thresholds coincide at USD 100,000, with only 99 strict exceedances. This is a tie-induced plateau rather than evidence of tail stability. The parental estimates also vary substantially across thresholds, and pooling does not consistently recover the parental reference. We do not select a preferred tail index or report theorem-based confidence bands for this cohort. Controlled independent censoring and empirical return-surface comparisons are left for a subsequent revision.

\section*{Discussion}
This study isolates a scalar homogeneity exponent shared by directions, under a joint-tail assumption rather than an assumption of common marginal indices. The three censoring regimes are covered at fixed positive $p_*$ without relying on an undamped product-limit tail integral. Covariance-aware direction pooling is variance optimal only within the prescribed linear class. The central distinction from scalar quantile extrapolation is the joint two-rate limit: absolute return surfaces amplify the common exponent error, while normalized shapes cancel the extrapolation logarithm. Further work should address the boundary second-order case $\rho=0$, estimated reference scales, increasing direction sets, and inferential validity under actual insurance censoring mechanisms.

\section*{Data and code availability}
The application uses the supplied Hurricane Ian OpenFEMA CSV extract. The accompanying package provides analysis scripts and aggregate outputs; no record-level insurance data are redistributed. The exact API extraction metadata have not been independently verified; consequently, full reconstruction of the supplied extract from the public archive is not established.

\section*{Statement on AI use}
The author used ChatGPT (OpenAI) to assist with bibliographic research, manuscript drafting and revision, mathematical derivations and proof review, simulation and data-processing code, and \LaTeX{} formatting. The author assumes responsibility for the mathematical content, numerical results, originality and scientific integrity of the work.

\appendix
\section{Auxiliary lemmas and technical results}\label{sec:localization}
\subsection{Second-order regular variation}\label{app:lem:SO}
\begin{proof}
The factorization of normalized survival ratios at $tv$ and regular variation of $A_2$ give
$D(vq)=F(q)D(v\one)+v^{\rho-\alpha}D(q)$.
Thus $g(v)=v^\alpha D(v\one)$ satisfies $g(vs)=g(v)+v^\rho g(s)$. Commuting $v,s$ and continuity yield $g(v)=c(v^\rho-1)/\rho$. The stated identity follows. For $v=2^m u$, $1\le u<2$, factor $S_X(tv;q)/S_X(t;q)$ into consecutive ratios at $2^jt$, $j=0,\ldots,m$, with factors $2$ and final $u$. On the compact $[1,2]\K$, \eqref{eq:SO} and positivity give log-ratio errors of order $A_2(2^jt)$ uniformly. Potter's bound with $\rho/2<0$ yields $A_2(2^jt)\le C A_2(t)2^{j\rho/2}$. Summation proves \eqref{eq:logbound}.
\end{proof}
\subsection{Directional localization and uniform Nelson--Aalen linearization}
Write $k=na_n$ (not necessarily integer), $u=b_n$, $S=\min_j Z_j/w_j$, and $H_*(t)=P(S>t)$. On the compact cross-section $\mathcal K_A$, $S/A\le R_q\le S$, where $R_q=\min_j Z_j/(w_jq_j)$. Thus localization uses the joint tail, not the marginal norm tail. Assume continuous coordinate margins, uniform directional regular variation, and the marked convergence stated in the main paper, including continuity of the finite directional boundaries. All suprema below may be interpreted in outer probability.

\paragraph{Exact mark and VC classes.} The minimum commutes with componentwise censoring. If the latent event minimum is no larger than the censoring minimum, an event-minimizing coordinate is an observed minimizer and is uncensored. Conversely, an uncensored observed minimizer forces the event minimum to equal the observed minimum. Hence the maximum of the marks over all minimizing coordinates is the correct directional mark, even at ties. The risk sets are upper orthants. The marked risk sets are their intersections with the union, over $j$, of $\{\delta_j=1\}\cap\bigcap_l\{q_l z_j/w_j\le q_j z_l/w_l\}$. These are finite Boolean combinations of half-spaces and mark sets, hence VC classes. Marked intervals and closed risk sets are VC as well.

For a bounded indicator class supported on $\{S>t\}$, let $h_t=H_*(t)$ and let $N$ be the number of observations in this set. Conditional on $N=m>0$, the retained observations have the conditional law $P_t=P(\cdot\mid S>t)$. Denote their empirical measure by $P_{t,m}$. For every member of the class,
\[
 (P_n-P)f=\frac{N}{n}(P_{t,N}-P_t)f
       +\left(\frac{N}{n}-h_t\right)P_tf,
\]
where the first term is zero when $N=0$. The conditional VC maximal inequality gives an expected supremum bounded by $C/\sqrt m$ for the conditional empirical difference. Since $|P_tf|\le1$, Jensen's inequality and the binomial variance formula give
\begin{align*}
 E^*\sup_f|(P_n-P)f|
 &\le \frac{C}{n}E\sqrt N+E|N/n-h_t|\\
 &\le C\sqrt{h_t/n}+\sqrt{h_t(1-h_t)/n}\\
 &\le C'\sqrt{h_t/n}.
\end{align*}
The same argument applies to closed sets under continuity of $S$. On a fixed positive radial interval, the conditional rare-event VC entropy bound and uniform radial regular variation imply stochastic equicontinuity in the radial argument: the squared $L_2$ distance between indicators at $x,y$ is bounded by the normalized mass of the intervening shell, uniformly in $q$, which tends to zero as $|x-y|\to0$. For joint angular equicontinuity one additionally needs continuity of marked boundaries and uniform convergence of the corresponding $L_2$ semimetrics; these conditions are retained explicitly.

\paragraph{Exact expansion.} Write $H=\overline H_q$, $D=H_{n,q}^- -H$, $E=H_{n,q}^{(1)}-H_q^{(1)}$, and $dH_q^{(1)}=H\,d\Lambda_q$. On positive risk sets the Nelson--Aalen error equals $L+R_1+R_2$, where
\begin{align*}
 L&=\int dE/H-\int (D/H)d\Lambda_q,\\
 R_1&=-\int D/H^2\,dE,\qquad
 R_2=\int D^2/(H^2H_{n,q}^-)\,dH_{n,q}^{(1)}.
\end{align*}
All integrals are over $(0,u]$ unless otherwise indicated. \paragraph{Step 1: control on a compact radial interval.}
Fix $0<\eta<1$. Uniform regular variation gives $H\asymp k/n$ on $(\eta u,u]$. The preceding localized bound yields $\sup|D|=O_P(\sqrt k/n)$, so the empirical risk is at least $H/2$ with probability tending to one. The total empirical marked mass on this interval is $O_P(k/n)$, since it is bounded by $P_n(S\ge\eta u)$. Consequently,
\[
 \sup_q|R_2(q)|\le O_P\left(\frac{k/n^2}{(k/n)^3}\right)
 O_P(k/n)=O_P(k^{-1}).
\]
For $R_1$, use radial coordinates and put $A=nD/\sqrt k$, $B=n(E(ux)-E(u\eta))/\sqrt k$, $h=nH/k$, and $C_n=A/h^2$. Then $R_1=-k^{-1}\int C_n\,dB$. The uniform risk convergence and radial equicontinuity of $A$ imply $\sup|C_n|=O_P(1)$ and
\[
 \lim_{\delta\downarrow0}\limsup_n P^*\{\omega(C_n,\delta)>\varepsilon\}=0,
\]
where the modulus takes the supremum over directions and radial pairs within distance $\delta$. For a fixed partition $\eta=x_0<\cdots<x_L=1$ of mesh at most $\delta$, replace $C_n$ on $(x_{l-1},x_l]$ by its value at $x_{l-1}$. The integral of this step function is bounded in absolute value by $2L\sup|C_n|\sup|B|=O_P(1)$ for fixed $L$. The error is bounded by $\omega(C_n,\delta)\operatorname{TV}(B)$. Here
\[
 \operatorname{TV}(B)\le\frac{n}{\sqrt k}
 \{P_n(S\ge\eta u)+P(S\ge\eta u)\}=O_P(\sqrt k).
\]
After multiplication by $1/\sqrt k$, the step integral tends to zero for each fixed partition, and the modulus term tends to zero in the successive limits $n\to\infty$, $\delta\downarrow0$. Thus $\sqrt k\sup_q|R_1(q)|=o_P(1)$ on this interval.

\paragraph{Step 2: localization down to a fixed central interval.}
Set $t_j=2^{-j}u$ and retain full blocks $I_j=(t_{j+1},t_j]$ with $t_{j+1}\ge t_0$, for a fixed sufficiently large $t_0$. The remaining central interval has endpoint at most $2t_0$. Uniform directional regular variation and Potter bounds imply $H_q(t)\asymp H_*(t_j)$ on $I_j$, with constants independent of $j,n,q$. Define
\[
 D_j=\sup_{q,t\in I_j}|D(q,t)|,\qquad
 M_j=\sup_{q,t\in I_j}|E(q,t)-E(q,t_{j+1})|.
\]
Both classes are supported on $S\ge t_{j+1}$; for the marked increments this follows because $R_q>t_{j+1}$ implies $S>t_{j+1}$. The localized inequality and the bounded ratio $H_*(t_{j+1})/H_*(t_j)$ give
\[
 E^*(D_j+M_j)\le C\sqrt{H_*(t_j)/n}.
\]
For any $0<\zeta<\kappa/2$, Potter's inequality, together with $nH_*(u)\sim k$, yields
\[
 \sqrt{\frac{k}{nH_*(t_j)}}\le C2^{-j\zeta}.
\]
The central interval has risk uniformly bounded below by $H_*(2At_0)>0$ and ordinary VC bounds of order $n^{-1/2}$. Summing the expected relative risk bounds over all full blocks and adding the central contribution proves
\[
 \sqrt k\sup_{q,0<t\le u}|D(q,t)/H_q(t)|=O_P(1).
\]
In particular the event $\mathcal A_n=\{H_{n,q}^-\ge H_q/2\text{ for all }q,t\le u\}$ has probability tending to one.

\paragraph{Step 3: negligible lower blocks.}
On $\mathcal A_n$, the exact hazard error satisfies
\[
 d(\widehat\Lambda_q-\Lambda_q)=dE/H_{n,q}^--(D/H_{n,q}^-)d\Lambda_q.
\]
The reciprocal empirical risk is nondecreasing and bounded on $I_j$ by $C/H_*(t_j)$. Summation by parts for the left-continuous risk reciprocal (with the corresponding one-sided endpoint convention) bounds the first integral by $2CM_j/H_*(t_j)$. The second is bounded by $CD_j/H_*(t_j)$ times $\Lambda_q(t_j)-\Lambda_q(t_{j+1})$. This hazard increment is uniformly bounded: it is the logarithm of the ratio of the two parent survivals, whose ratio is bounded by uniform regular variation. Thus, writing $L_j$ for the restriction of $L$ to $I_j$, we obtain
\begin{align*}
 &E^*\left[\ind_{\mathcal A_n}\sqrt k\sup_q
 |(\widehat\Lambda_q-\Lambda_q)(I_j)|\right]
 \le C2^{-j\zeta},\\
 &E^*\left[\sqrt k\sup_q|L_j(q)|\right]\le C2^{-j\zeta}.
\end{align*}
The second bound follows by the identical integration-by-parts estimate with the deterministic reciprocal risk. On the central interval the corresponding bounds are $O(\sqrt{k/n})$, since both the inverse risk and cumulative parent hazard are uniformly bounded. For a fixed integer $J$, the triangle inequality and Markov's inequality therefore bound the limiting probability that the normalized lower-region remainder exceeds $\varepsilon>0$ by
\[
 \frac{C}{\varepsilon}\sum_{j\ge J}2^{-j\zeta}
 =\frac{C2^{-J\zeta}}{\varepsilon(1-2^{-\zeta})}.
\]
Here the probability of $\mathcal A_n^c$ vanishes. Apply Step 1 with $\eta=2^{-J}$, then let $J\to\infty$. This proves the claimed uniform linearization,
\[
 \sqrt k\sup_q|\widehat\Lambda_q(u)-\Lambda_q(u)-L(q)|=o_P(1).
\]

\paragraph{Influences and covariance.} With $r=R_q/u$, the limiting log-survival influence is $\xi_q=J(q)^{-1}[p_*(r\wedge1)^\kappa-\Delta r^\kappa\mathbf1_{r\le1}]$. Its squared norm is $p_*/J(q)$, by integrating separately below and above one against $J(q)\kappa r^{-\kappa-1}dr$ with Bernoulli mark $p_*$. The exponent score influence is supported on $r>1$ and has zero integral; hence its inner product with $\xi_q$ is zero in the same direction. Cross-direction covariances are the corresponding marked-measure inner products. These calculations do not require $p_*>1/2$.

\paragraph{Marked empirical-process convergence.} Put $S=\min_j Z_j/(w_jb_n)$, $k=na_n$, $\nu_n=k^{-1}\sum_i\delta_{(Z_i/b_n,\delta_i)}$, and $\bar\nu_n=E\nu_n$. For the class of influences $\xi_q$ in \eqref{eq:xi}, an envelope is $E_0=C(1\wedge S^\kappa)$. For any $0<\eta<\kappa$, Potter bounds and integration of the tail probability give
\[
 \limsup_n\bar\nu_n(E_0^2\ind_{S\le a})\le C a^{\kappa-\eta},\qquad
 \limsup_n\bar\nu_n(E_0^2\ind_{S>M})\le C M^{-\kappa+\eta}.
\]
On $a<S\le M$, marked regularity and compactness of the direction set imply uniform convergence of the integrals of products of influences: along any convergent sequence of directions, the integrands converge at every point except the limiting mixed-mark ties and radial boundaries, which have zero limiting mass. The same argument applies to the squared differences. The envelope bounds remove the two truncations.

The class has polynomial covering numbers relative to its envelope. Indeed the subgraphs of $(W(q)\wedge1)^\kappa$ are intersections of coordinate threshold sets, and the mark and radial indicator classes are finite Boolean combinations of half-spaces. Bounded sums and products preserve polynomial covering bounds, also after division by the fixed envelope (use the probability measure proportional to $E_0^2$ times the covering measure). Scalar coefficients $J(q)^{-1}$ range over a compact interval. Consequently the localized VC inequality on each compact annulus and the envelope bounds yield uniform convergence in probability of $\nu_n(fg)$ to $\nu(fg)$ for these influences. The same conclusions hold after adjoining finitely many score influences: their unbounded log envelopes are controlled by \eqref{eq:potter} and the squared log-tail bound in Theorem~\ref{th:score}.

For completeness, the centered array $\sqrt k(\nu_n-\bar\nu_n)$ has Gaussian finite-dimensional limits by Lindeberg's theorem, using bounded truncations and then the squared envelope tails. The centering correction vanishes: on $S>a$ the probability is $O(a_n)$, while on $S\le a$ Cauchy--Schwarz bounds the correction by the small-radius second moment. Symmetrization gives a conditional Rademacher process with sub-Gaussian increments in the empirical $L^2(\nu_n)$ metric. For the difference class with limiting $L^2(\nu)$ radius at most $\delta$, the empirical radius is at most $\delta+o_P(1)$. Its entropy integral is bounded by a constant times $\int_0^{\delta+o_P(1)}\sqrt{\log(C(1+\|E_0\|_{\nu_n,2})/t)}\,dt$ for the bounded influence class. This tends to zero in probability as $\delta\downarrow0$; the global entropy bound is uniformly integrable by the bounded expected squared envelope norm. Symmetrization and Markov's inequality therefore give asymptotic equicontinuity. Compactness and the marked semimetric continuity give total boundedness. This proves the joint empirical Gaussian limit for the limiting influence class and the finite score coordinates.

\paragraph{Transfer of the deterministic hazard influences.}
We establish the anchor transfer without invoking the companion's compact anchor theorem. Fix $0<e<1$, write $H_{n}^{0}(v;q)=P(W(q)>v)/a_n$ and $M_n^0(v;q)=P(W(q)\le v,\Delta(q)=1)/a_n$. On $[e,1]$, the risk converges uniformly to $h(v;q)=J(q)v^{-\kappa}$, bounded away from zero. The cumulative increments of $M_n^0$ converge uniformly to those of $m_q(dv)=\alpha J(q)v^{-\kappa-1}dv$. Uniformity follows from the compact marked convergence and the continuity of the limiting radial boundaries. Define the centered processes
\[
 U_n(v;q)=r_n^{-1}\sum_i(\ind\{W_i(q)\ge v\}-P(W(q)\ge v)),
\]
\[
 V_n(v;q)=r_n^{-1}\sum_i(\Delta_i(q)\ind\{e<W_i(q)\le v\}-P(e<W(q)\le v,\Delta(q)=1)).
\]
The localized VC argument above gives joint tightness and radial equicontinuity on this interval, uniformly in $q$. The negative linearized hazard increment, multiplied by $r_n$, is exactly
\[
 -\int_{(e,1]}(H_n^0)^{-1}dV_n+
 \int_{(e,1]} U_n(H_n^0)^{-2}dM_n^0.
\]
In the first integral, integrate by parts: the reciprocal risks are monotone with uniformly bounded variation, and converge uniformly to $h^{-1}$. Approximate $V_n$ by step functions on a fixed radial partition. The error is bounded by its radial modulus times the uniformly bounded variation (including endpoint terms). The step integrals converge uniformly after replacing the reciprocal risk by $h^{-1}$. In the second integral, approximate $U_n$ by step functions in the same manner; the positive measures $(H_n^0)^{-2}dM_n^0$ have bounded mass and their interval masses converge uniformly to those of $h^{-2}dm_q$, by uniform risk convergence and a fixed partition approximation of the continuous limiting reciprocal risk. Taking the mesh to zero after $n\to\infty$ proves that both replacements have error $o_P(1)$ uniformly in $q$.

The resulting expression is the centered empirical process applied to
\[
 \xi_{q,e}=\frac{p_*}{J(q)}\big[(W(q)\wedge1)^\kappa-e^\kappa\big]\ind\{W(q)>e\}
 -\frac{\Delta(q)W(q)^\kappa}{J(q)}\ind\{e<W(q)\le1\}.
\]
Indeed, the first integral contributes the negative marked term, while integrating $h^{-2}dm_q$ against the risk indicator contributes the positive term. The difference $\xi_q-\xi_{q,e}$ has envelope $C\min(S^\kappa,e^\kappa)$, where $S$ is the normalized diagonal radius. Potter bounds and the small-radius moment estimate above give a limiting upper bound $Ce^{\kappa-\eta}$ for its squared envelope norm under $\bar\nu_n$. The difference class has polynomial relative covering numbers by the same subgraph and weighted-envelope argument as above (with the fixed cutoff $e$). Symmetrization and the conditional entropy integral bound its expected centered-process supremum by a constant times the square root of that second moment. Hence this difference is negligible as $e\downarrow0$. The lower radial block estimate already proved removes the omitted part of the actual linearized hazard with the same successive limits. Together with the uniform linearization this yields
\[
 \sup_{q\in\K}|r_n\log(\widetilde p_n(q)/p_n(q))-\mathbb W_n(\xi_q)|=o_P(1),
 \qquad \mathbb W_n=r_n(\nu_n-\bar\nu_n).
\]
The joint empirical-process convergence above now proves the deterministic-threshold anchor limit and its joint convergence with the score coordinates.

\section{Proofs for joint tail index estimation and optimal weighting}
\subsection{Joint score limit}\label{app:th:score}
\begin{proof}
For fixed $j$, write $H_n(v)=p_n(vq_j)c_n(vq_j)$ and let
$B_n(v)=-\log[p_n(vq_j)/p_n(q_j)]-\alpha\log v$. The population event hazard along this ray is $-d\log p_n(vq_j)$ by independence and continuity. Fubini gives
\[
 \Ee e_T(W)=\int_1^T H_n(v)\,dv/v,\qquad
 \Ee s_{j,T}=\int_1^T H_n(v)\,d B_n(v).
\]
The exposure expectation divided by $a_n$ tends to $J(q_j)\mathcal I_\kappa(T)$ by \eqref{eq:marked}--\eqref{eq:potter}; its empirical counterpart divided by $r_n^2$ has the same limit, by the second moment bound below. Lemma~\ref{lem:SO} yields
\[
 B_n(v)/A_2(b_n)\longrightarrow
 -[c+\rho d(q_j)]\int_1^v s^{\rho-1}ds
\]
uniformly on compact radial intervals. Integration by parts against the monotone $H_n/a_n$, which converges uniformly on these intervals to $J(q_j)v^{-\kappa}$, gives
\[
 (a_n A_2(b_n))^{-1}\Ee s_{j,T}\to
 -J(q_j)[c+\rho d(q_j)]\mathcal I_{\kappa-\rho}(T).
\]
For $T=\infty$ the same follows because \eqref{eq:logbound} and integration by parts bound the absolute omitted integral on $(L,\infty)$ by $2C A_2(b_n)H_n(L)$. This argument does not require a derivative of the second-order expansion.

All finite directional score products have limits under the normalized marked laws: truncate at $W\le L$ in each relevant direction, approximate the exposure by integrals of risk indicators, and use marked convergence and continuity at finite endpoints. For untruncated exposures, \eqref{eq:potter} gives uniformly
\[
 a_n^{-1}\Ee[(1+\log^+ W)^2\ind\{W>L\}]
 \le C L^{-\kappa+\eta}(1+(\log L)^2).
\]
Cauchy--Schwarz and this uniform-integrability bound handle cross products. It also verifies the triangular-array Lindeberg condition at $r_n\to\infty$ by taking $L=\exp(c_0 r_n)$, for any $c_0>0$. Centered product terms divided by $a_n$ vanish. The ordinary triangular-array CLT and Slutsky's theorem prove the result for deterministic cutoffs.

For the adaptive endpoint, consider the difference between the untrimmed score and the score cut at $t\ge L$. It equals
$\Delta\ind\{W>t\}-\alpha\log^+(W/t)$.
The expected supremum of the centered sum of the marked indicators on $t\ge L$ is bounded by $C\sqrt{nH_n(L)}$; condition on the count on $\{W>L\}$ and apply the bounded VC maximal inequality. For the exposure, Fubini and the binomial variance give
\[
 \Ee\sup_{t\ge L}\left|\sum_i(\log^+(W_i/t)-\Ee\log^+(W_i/t))\right|
 \le\int_L^\infty \sqrt{nH_n(v)}\,dv/v.
\]
After division by $r_n$ both bounds are $O(L^{-(\kappa-\eta)/2})$. For their mean score difference the preceding integration-by-parts bound gives a normalized bound $O(r_n A_2(b_n)L^{-\kappa+\eta})$. Since $T_{n,j}\to_P\infty$, the two scores divided by $r_n$ differ by $o_P(1)$ in the successive limits $n\to\infty$, $L\to\infty$. The exposure difference divided by $r_n^2$ is negligible by the same tail expectation bound and Markov's inequality. Thus the adaptive and full ratios differ by $o_P(r_n^{-1})$ even though the adaptive cutoff is selected from the observations. Under (R) alone, marked convergence, the same log-moment bound and the exposure LLN give consistency of the fixed and full ratios; the adaptive discarded exposure and failure fraction vanish by the tail expectation bound.

For the diagonal covariance calculation, on $\{W(q_j)>1\}$ the normalized radial measure has mass $J(q_j)$, $\log W$ has exponential rate $\kappa$, and the mark is Bernoulli with probability $p_*$ independent of $\log W$, by \eqref{eq:marked}. Let $l=\log T_j$. Conditional on this set,
$\Ee[d_{T_j}^2]=p_*(1-e^{-\kappa l})$,
$\Ee[d_{T_j}e_{T_j}]=p_*\kappa\int_0^l x e^{-\kappa x}dx$ and
$\Ee[e_{T_j}^2]=2\int_0^l x e^{-\kappa x}dx$.
Using $\alpha=p_*\kappa$ gives
$\nu(s_{j,T_j}^2)=\alpha e_j$ and the formula.

For joint convergence with the anchor in \eqref{eq:anchor}, apply the joint marked empirical-process convergence and deterministic influence transfer proved in Section~\ref{sec:localization}. The upper score truncation is removed using the squared log-tail bound above. All limiting covariances are inner products under the same marked measure $\nu$.
\end{proof}
\subsection{Random-threshold score transfer}\label{app:prop:randomscore}
\begin{proof}
We separate the threshold consistency, stochastic fluctuation, deterministic bias and covariance arguments. Throughout this proof put $v_n=\widehat b_n/b_n$, $\nu_{n,k}=k^{-1}\sum_i\delta_{(Z_i/b_n,\delta_i)}$ and $\bar\nu_{n,k}=E\nu_{n,k}$.

\paragraph{Step 1: Consistency of the threshold.} For $x>0$ let $N_n(x)=\sum_i\ind\{S_i>b_nx\}$. Regular variation and $na_n/k\to1$ give
\[
 E[N_n(x)/k]\to x^{-\kappa},\qquad
 \operatorname{Var}(N_n(x)/k)\le E N_n(x)/k^2=O(k^{-1}).
\]
For $0<\epsilon<1$, the event $N_n(1-\epsilon)>k$ and $N_n(1+\epsilon)<k$ has probability tending to one by Chebyshev's inequality. On this event the order statistic lies between $b_n(1-\epsilon)$ and $b_n(1+\epsilon)$. Thus $v_n\to_P1$.

\paragraph{Step 2: Local stochastic equicontinuity.} Fix a direction and write $s_v=\Delta\ind\{v<W\le vT\}-\alpha\log^+(W/v\wedge T)$. The marked radial law gives $\nu(s_v)=0$ for every $v>0$. For $|v-1|\le\delta<1/2$, define $B_\delta=\{|W-1|\le\delta\}\cup\{|W-T|\le T\delta\}$.
The map $x\mapsto (x\vee0)\wedge\log T$ is 1-Lipschitz. Applying it to $\log W-\log v$ shows that
\[
 |s_v-s_1|\le \ind_{B_\delta}+2\alpha\delta\ind\{W>1/2\}=:G_\delta.
\]
By the continuous radial density, $\limsup_n\bar\nu_{n,k}(G_\delta^2)\le C\delta$. To justify the maximal bound, condition on the observations and introduce independent Rademacher signs. The interval indicators and the clipped logarithms have polynomial covering numbers (their subgraphs are threshold sets or finite intersections of threshold sets). Their differences have polynomial covering numbers relative to the fixed envelope $C\ind\{S/b_n>1/2\}$. In the empirical $L^2(\nu_{n,k})$ metric the difference class has radius at most $D_n=\sqrt{\nu_{n,k}(G_\delta^2)}$. If $M_n$ denotes the empirical norm of the fixed envelope, the conditional entropy integral bounds the expected supremum of the signed sum, normalized by $\sqrt k$, by
\[
 C\int_0^{D_n}\sqrt{\log(C(1+M_n/x)^C)}\,dx.
\]
Here $E M_n^2=O(1)$ and $\limsup_n E D_n^2\le C\delta$. The integral is bounded by $C M_n$ and tends to zero in probability in the successive limits $n\to\infty$, $\delta\downarrow0$ (split at $M_n\le K$, $D_n\le\eta$). Bounded second moments of $M_n$ give uniform integrability. Symmetrization and Markov's inequality therefore imply, for each $\epsilon>0$,
\[
 \lim_{\delta\downarrow0}\limsup_n P\left(\sup_{|v-1|\le\delta}
 |\sqrt k(\nu_{n,k}-\bar\nu_{n,k})(s_v-s_1)|>\epsilon\right)=0.
\]
Together with Step 1 this proves that the centered score difference at $v_n$ is $o_P(1)$.

\paragraph{Step 3: Uniform bias.} Set $H_{n,v}(x)=P(W>vx)$ and
\[ B_{n,v}(x)=-\log[S_X(b_nvx;q)/S_X(b_nv;q)]-\alpha\log x. \] The hazard identity gives $E s_v=\int_1^T H_{n,v}\,dB_{n,v}$. Lemma~\ref{lem:SO}, the uniform convergence theorem for regular variation and the compact second-order assumption imply, uniformly for $v\in[1/2,2]$ and $x\in[1,T]$,
\[
 B_{n,v}(x)/A_2(b_n)=-v^\rho[c+\rho d(q)]\int_1^x y^{\rho-1}dy+o(1).
\]
The normalized risk $H_{n,v}/a_n$ converges uniformly to $J(q)(vx)^{-\kappa}$ and is monotone in $x$. Integration by parts bounds the integral of the remainder by its supremum times the endpoint risk plus the total variation of the risk, uniformly bounded after normalization. Integrating the smooth leading term and using $\sqrt k A_2(b_n)\to\lambda$ yields
\[
 \sqrt k\bar\nu_{n,k}(s_v)=-\lambda J(q)v^{\rho-\kappa}[c+\rho d(q)]\mathcal I_{\kappa-\rho}(T)+o(1).
\]
Continuity at one proves that the normalized mean score difference is negligible.

\paragraph{Step 4: Ratio and covariance.} Put $E_v=\log^+(W/v\wedge T)$. The Lipschitz bound above gives $|E_v-E_1|\le2|v-1|\ind\{W>1/2\}$ near one. The empirical mass of this last set is $O_P(1)$, so $\nu_{n,k}(E_{v_n})-\nu_{n,k}(E_1)=o_P(1)$. The deterministic exposure converges to $e_j>0$ by the bounded triangular-array law of large numbers. Since
\[
 \sqrt k(\widehat\alpha_j(v)-\alpha)=\frac{\sqrt k\nu_{n,k}(s_v)}{\nu_{n,k}(E_v)},
\]
Steps 2 and 3 and tightness of the numerator at one prove the claimed transfer. For the covariance, the shell envelope gives $\nu_{n,k}((s_{v_n}-s_1)^2)=o_P(1)$: on $|v_n-1|\le\delta$ use Markov's inequality and the bound on $E D_n^2$, then let $\delta\downarrow0$. Replacing $\alpha$ by its consistent estimate and $e_j$ by the empirical exposure changes the influence by $o_P(1)$ in empirical $L^2$. For any two such influences, Cauchy--Schwarz bounds the difference of their empirical inner products by the product of the replacement norm and a tight influence norm. The deterministic covariance converges by the bounded triangular-array law of large numbers. Thus the random-threshold covariance is consistent. Positive definiteness and continuity of inversion give consistent weights. Since both weight vectors sum to one, the weight replacement multiplies only the centered score vector, which is $O_P(k^{-1/2})$. This proves the final assertion for finite cutoffs.

\paragraph{Step 5: Infinite and adaptive endpoints.} We now remove the finite upper endpoint without assuming that the selected threshold is independent of the sample. Write $s_{v,t}$ for the score at reference multiplier $v$ and absolute upper endpoint $t>v$. For $v\in[1/2,2]$ and $t\ge L>2$,
\[
 s_{v,\infty}-s_{v,t}=D_t:=\Delta\ind\{W>t\}-\alpha\log^+(W/t).
\]
The right-hand side does not depend on $v$. Let $H_n(t)=P(W>t)$ and fix $0<\eta<\kappa$. Potter's bound gives $H_n(t)/a_n\le C t^{-\kappa+\eta}$ for $t\ge L$. Conditioning on the count above $L$ and applying the bounded VC maximal inequality to the marked upper intervals gives
\[
 E\sup_{t\ge L}|\sqrt{k}(\nu_{n,k}-\bar\nu_{n,k})(\Delta\ind\{W>t\})|
 \le C\sqrt{nH_n(L)/k}.
\]
For the exposure term, use $\log^+(W/t)=\int_t^\infty\ind\{W>x\}\,dx/x$. Tonelli's theorem and the binomial variance bound give
\[
 E\sup_{t\ge L}|\sqrt{k}(\nu_{n,k}-\bar\nu_{n,k})(\log^+(W/t))|
 \le \int_L^\infty\sqrt{nH_n(x)/k}\,\frac{dx}{x}
 \le C L^{-(\kappa-\eta)/2}.
\]
For the mean, the hazard identity gives $ED_t=\int_t^\infty H_n(x)\,dB_n(x)$, where
\[ B_n(x)=-\log[S_X(b_nx;q)/S_X(b_n;q)]-\alpha\log x. \] Lemma~\ref{lem:SO} bounds $|B_n(x)|$ by $CA_2(b_n)$ uniformly for $x\ge1$. Integration by parts on $[t,M]$, followed by $M\to\infty$, bounds $|ED_t|$ by $2CA_2(b_n)H_n(t)$; the boundary at infinity vanishes since $H_n(M)\to0$. Hence
\[
 \sup_{t\ge L}|\sqrt{k}\bar\nu_{n,k}(D_t)|\le C L^{-\kappa+\eta}.
\]
Markov's inequality now implies that the supremum of $|\sqrt{k}\nu_{n,k}(D_t)|$ tends to zero in probability in the successive limits $n\to\infty$, $L\to\infty$.

For the full score at $v_n$, compare with the finite relative cutoff $T=L$ (absolute endpoint $v_nL$). On $v_n\in[1/2,2]$ this endpoint is at least $L/2$. The preceding bounds apply both at $v_n$ and at one. Steps 2--3 apply for each fixed $L$; the triangle inequality followed by $L\to\infty$ proves negligible full-score numerator replacement. The full exposure is Lipschitz in $\log v$ on the rare region $W>1/2$, as in Step 4. Its empirical mean at one converges by truncation and the integrable log-tail bound. The ratio transfer follows.

For the adaptive endpoint the absolute upper endpoint is the directional $m_n$th largest radius in units of $b_n$, or $v_n$ if larger. For every fixed $L$, the count above $L$ divided by $k$ converges to $J(q)L^{-\kappa}>0$, whereas $m_n/k\to0$. Thus the absolute endpoint exceeds $L$ with probability tending to one. The same supremum bound proves negligible numerator replacement by the full score, at either reference threshold. The discarded exposure is bounded by $\log^+(W/L)$ on this event, whose normalized empirical expectation tends to zero as $L\to\infty$. This proves the adaptive ratio transfer as well.

Finally, for either endpoint replacement, the squared score and exposure differences are bounded on the relevant event by $C(1+\log^+W)^2\ind\{W>L/2\}$. The normalized expectation is at most $C L^{-\kappa+\eta}(1+\log^2 L)$ by Potter's bound and tail integration. Markov's inequality, the finite-cutoff shell argument of Step 4, and the successive limits therefore yield empirical quadratic convergence of the full and adaptive influences to the deterministic full influence. The product and weight arguments of Step 4 apply unchanged. This establishes all the asserted transfers.
\end{proof}
\subsection{Feasible variance-optimal pooling}\label{app:th:pool}
\begin{proof}
We first establish consistency of the estimated influence vectors in empirical quadratic norm. We then study the weights, the variance criterion and the cross-fitted estimator separately.

\paragraph{Step 1. Empirical quadratic convergence.}
Write $P_n^*f=r_n^{-2}\sum_{i=1}^n f(W_i,\Delta_i)$, where the argument denotes the entire directional observation, and $\|f\|_n^2=P_n^*f^2$. For a fixed bounded truncation of a score product $f$, supported on the union of the directional exceedance sets, $E f^2=O(a_n)$. Independence gives $\operatorname{Var}(P_n^*f)\le n E f^2/r_n^4=O(r_n^{-2})$.
Its expectation converges to $\nu(f)$ by marked convergence at continuity endpoints. To remove the truncation, the squared log-tail bound in the proof of Theorem~\ref{th:score} implies, for each direction $j$,
\[
 E P_n^*[(1+\log^+W(q_j))^2\ind\{W(q_j)>L\}]
 \le C L^{-\kappa+\eta}(1+\log^2 L),\qquad 0<\eta<\kappa.
\]
Thus Markov's inequality makes the squared norm of the discarded score arbitrarily small in probability as $L\to\infty$. Cauchy--Schwarz controls each discarded cross product by the product of this norm and a score norm bounded in probability. The same tail bound holds for the limiting measure by its radial law. Taking the limits successively gives $P_n^*(\phi_j\phi_l)\to_P\Sigma_{jl}$.

For an adaptive cutoff, on $\{T_{n,j}\ge L\}$ the difference from the full score is bounded in absolute value by $(1+\alpha\log^+ W(q_j))\ind\{W(q_j)>L\}$. The preceding estimate and $P(T_{n,j}<L)\to0$ show that its empirical squared norm is $o_P(1)$. The exposure difference satisfies the same argument. For a fixed cutoff there is no such difference. Let $s_j^{(n)}$ and $e_j^{(n)}$ denote the actual score and exposure functions before parameter estimation. Since $\widehat e_j\to_P e_j>0$, $\widehat\alpha_j\to_P\alpha$ and $\|e_j^{(n)}\|_n=O_P(1)$, the identity
\[
 \widehat\phi_j-\phi_j=
 \frac{s_j^{(n)}-s_{j,T_j}}{\widehat e_j}
 +s_{j,T_j}\left(\frac1{\widehat e_j}-\frac1{e_j}\right)
 -\frac{(\widehat\alpha_j-\alpha)e_j^{(n)}}{\widehat e_j}
\]
shows that $\|\widehat\phi_j-\phi_j\|_n=o_P(1)$. In particular, $\|\widehat\phi_j\|_n=O_P(1)$. Expanding the difference of products and applying Cauchy--Schwarz gives
\[
 |P_n^*(\widehat\phi_j\widehat\phi_l-\phi_j\phi_l)|
 \le \|\widehat\phi_j-\phi_j\|_n\|\widehat\phi_l\|_n
 +\|\phi_j\|_n\|\widehat\phi_l-\phi_l\|_n=o_P(1).
\]
Finally $\widehat r_n/r_n\to_P1$ converts $P_n^*$ to the empirical normalization in $\widehat\Sigma$. Since $m$ is fixed, entrywise convergence implies convergence in matrix operator norm.

\paragraph{Step 2. Feasible weights and their limit.}
Positive definiteness implies that the smallest eigenvalue of $\Sigma$ is strictly positive. The operator-norm convergence and $\zeta_n\to_P0$ therefore imply that $\widehat\Sigma+\zeta_n I$ is positive definite with probability tending to one. Continuity of inversion and positivity of $\one_m^\top\Sigma^{-1}\one_m$ give $\widehat w\to_P w^*$. Both weight vectors sum to one. Consequently
\[
 r_n(\widehat\alpha-\alpha)=
 (w^*)^\top r_n(\widehat{\boldsymbol\alpha}-\alpha\one_m)
 +(\widehat w-w^*)^\top r_n(\widehat{\boldsymbol\alpha}-\alpha\one_m).
\]
The last term is $o_P(1)$ by Cauchy--Schwarz and tightness from Theorem~\ref{th:score}. Slutsky's theorem gives the asserted limit, jointly with the anchor.

\paragraph{Step 3. Variance minimization.}
For any admissible $w$, put $d=w-w^*$, so $d^\top\one_m=0$. Since $\Sigma w^*=\one_m/(\one_m^\top\Sigma^{-1}\one_m)$, $w^\top\Sigma w=(w^*)^\top\Sigma w^*+d^\top\Sigma d$.
The second term is nonnegative and vanishes only at $d=0$. Substitution gives the stated minimum. This minimizes variance, not necessarily the second moment of the limiting error when $\lambda b\ne0$.

\paragraph{Step 4. Cross-fitting.}
For simplicity take even $n$ and denote the two half-sample directional vectors by $\widehat{\boldsymbol\alpha}^{(h)}$, $h=1,2$. Each has normalization $r_n/\sqrt2$, and the preceding consistency argument applies to each half. Thus the difference between the cross-fitted estimate and the average using $w^*$ is $o_P(r_n^{-1})$, by the same centered-weight identity as in Step 2. At the common deterministic threshold the ratio expansion in Theorem~\ref{th:score} gives, componentwise,
\[
 r_n(\widehat\alpha_j^{(h)}-\alpha)
 =\frac{2}{r_n}\sum_{i\in I_h}(\phi_j(W_i,\Delta_i)-E\phi_j(W,\Delta))
 +\lambda b_j+o_P(1).
\]
Indeed the half-sample exposure divided by $r_n^2/2$ converges to $e_j$, and the normalized half-sample mean score has the same deterministic bias as the full sample. Adaptive endpoints can be replaced by their full-score counterparts using the tail argument of Theorem~\ref{th:score}. Averaging the two expansions yields the full-sample linear representation, including its bias, up to $o_P(1)$. The difference from the full-sample pooled estimate is therefore negligible at rate $r_n$, which also preserves joint convergence with the full-sample anchor.
\end{proof}

\section{Proofs for extreme quantile surfaces}
\subsection{Two-rate quantile limit}\label{app:th:quantile}
\begin{proof}
We separate the deterministic extrapolation error from the stochastic errors of the common exponent and the directional survival anchors. All uniform norms below are over $\K$.

\paragraph{Step 1. Uniform deterministic extrapolation.}
For any fixed $M>1$, uniform regular variation gives
\[
 \inf_{q\in\K}\frac{S_X(Mb_n;q)}{\varepsilon_n}
 =e^{h_n}\{M^{-\alpha}\inf_{q\in\K}F(q)+o(1)\}\longrightarrow\infty.
\]
Here the infimum of $F$ is positive by continuity and compactness. Monotonicity therefore gives $\inf_q Q_n(q)/b_n\to\infty$. By Lemma~\ref{lem:SO},
\begin{equation}\label{eq:extrap}
 \log(Q_n(q)/b_n)=\alpha^{-1}\log[p_n(q)/\varepsilon_n]+D_n(q),
 \qquad \|D_n\|_\infty=O(|A_2(b_n)|).
\end{equation}

\paragraph{Step 2. Radial fluctuations.}
Set $U_n=r_n(\widehat\alpha-\alpha)$ and $V_n(q)=r_n\log(\widetilde p_n(q)/p_n(q))$. The joint score and anchor limit and the pooling result imply joint weak convergence of $(U_n,V_n)$ to $(Z_\alpha,Z_0)$, in particular $|U_n|+\|V_n\|_\infty=O_P(1)$. With probability tending to one $\widehat\alpha>\alpha/2$. On that event the exact identity
\[
 r_n(\widehat\alpha^{-1}-\alpha^{-1})
 =-\frac{U_n}{\alpha\widehat\alpha}
 =-\frac{U_n}{\alpha^2}+o_P(1)
\]
follows by consistency. Taking logarithms in \eqref{eq:Q} and subtracting \eqref{eq:extrap} gives
\begin{align*}
 \frac{r_n}{h_n}\log\frac{\widehat Q_n(q)}{Q_n(q)}
 ={}&-\frac{U_n}{\alpha\widehat\alpha}
 \left(1+\frac{\log F_n(q)}{h_n}\right)
 +\frac{V_n(q)}{h_n\widehat\alpha}-\frac{r_nD_n(q)}{h_n}.
\end{align*}
Uniform convergence of $F_n$ to a positive continuous function gives $\|\log F_n\|_\infty=O(1)$. The second term is $O_P(h_n^{-1})$ uniformly, and the last is $O(h_n^{-1})$ since $r_n|A_2(b_n)|=O(1)$. Thus the uniform difference from $-U_n/\alpha^2$ is $o_P(1)$, proving \eqref{eq:rateRad}.

\paragraph{Step 3. The true angular shape.}
Put $t_n=Q_n(\one)$. The inequalities $S_X(At;q=\one)\le S_X(t;q)\le S_X(t;\one)$ imply $1/A\le R_n(q)\le1$ by the generalized inverse definition. By continuity,
\[
 \frac{S_X(t_n;R_n(q)q)}{S_X(t_n;\one)}=1.
\]
The arguments $R_n(q)q$ belong to the fixed positive compact $[1/A,A]^d$. Homogeneity of the first-order limit and \eqref{eq:SO} therefore give $R_n(q)^{-\alpha}F(q)=1+O(|A_2(t_n)|)$
uniformly. Taking logarithms (the right side is uniformly bounded away from zero for large $n$) yields
\[
 \|\log R_n-\alpha^{-1}\log F\|_\infty=O(|A_2(t_n)|).
\]
Since $t_n/b_n\to\infty$ and $\rho<0$, Potter's bound with exponent $\rho/2<0$ gives $|A_2(t_n)/A_2(b_n)|\le C(t_n/b_n)^{\rho/2}\to0$. Consequently the last uniform error multiplied by $r_n$ tends to zero.

\paragraph{Step 4. Angular fluctuations and joint convergence.}
The exact ratio identity gives
\begin{align*}
 r_n\log(\widehat R_n/R_n)
 ={}&\widehat\alpha^{-1}r_n\log(\widehat F_n/F)
 -\frac{U_n}{\alpha\widehat\alpha}\log F
 +r_n(\alpha^{-1}\log F-\log R_n).
\end{align*}
The first numerator equals $V_n(q)-V_n(\one)+r_n\log(F_n(q)/F(q))$. By \eqref{eq:SO}, the last deterministic component converges uniformly to $\lambda d(q)$. The last term of the displayed decomposition vanishes by Step 3. The joint continuous mapping theorem applied to $(U_n,V_n)$ now proves both limits simultaneously: the two leading expressions are continuous linear maps into $\ell^\infty(\K)$, and their uniform remainder norms converge to zero in probability. This establishes \eqref{eq:rateShape} without any independence assumption between the exponent and the anchors.

\paragraph{Step 5. Relative errors.}
For a real $x$, $|e^x-1-x|\le x^2 e^{|x|}/2$. The radial log error has uniform norm $O_P(h_n/r_n)$, so the scaled exponential remainder is $O_P(h_n/r_n)=o_P(1)$. The angular log error has uniform norm $O_P(r_n^{-1})$, and its remainder at rate $r_n$ is $O_P(r_n^{-1})=o_P(1)$. This proves the corresponding joint relative-error limits.
\end{proof}
\subsection{Random-threshold anchor and surface transfer}\label{app:prop:randomsurface}
\begin{proof}
Write $v_n=\widehat b_n/b_n\to_P1$. Denote the Nelson--Aalen survival evaluated at $b_nv$ by $\widetilde p_n(q;v)$ and its population counterpart by $p_n(q;v)=S_X(b_nv;q)$. The anchor linearization above extends uniformly to $v\in[1/2,2]$:
\[
 r_n\log\{\widetilde p_n(q;v)/p_n(q;v)\}
 =\mathbb W_n(\xi_{q,v})+o_P(1),
\]
where
\[
 \xi_{q,v}=J(q)^{-1}\{p_*(W(q)\wedge v)^\kappa-
 \Delta(q)W(q)^\kappa\ind\{W(q)\le v\}\}.
\]
To see this, carry out the compact hazard argument on $[e,2]$ and stop each integral at $v$. The reciprocal risk is bounded there; the fixed-partition approximation includes one final partial interval, whose error is bounded by the radial modulus and the bounded variation of the integrators. The lower-block estimates do not depend on the upper endpoint. The enlarged power and cutoff classes have the same polynomial relative entropy and an envelope $C(1\wedge S^\kappa)$. For $|v-1|\le\delta<1/2$, the squared difference of the influences is bounded by $C\delta^2\ind\{W>1/2\}+C\ind\{1-\delta<W\le1+\delta\}$. Its limiting integral is $O(\delta)$ uniformly in $q$ by \eqref{eq:marked}. The empirical equicontinuity argument therefore yields
\[
 \sup_q|\mathbb W_n(\xi_{q,v_n}-\xi_{q,1})|=o_P(1).
\]
The compact second-order expansion gives uniformly in $q$,
\[
 \log\{p_n(q;v_n)/p_n(q;1)\}
 =-\alpha\log v_n+o_P(r_n^{-1}),
\]
since the second-order coefficient $d(vq)-d(q)$ is continuous and vanishes at $v=1$. Combining these displays gives the same identity with $\widetilde p_n$ in place of $p_n$. Proposition~\ref{prop:randomscore} gives $r_n(\widehat\alpha(v_n)-\widehat\alpha(1))=o_P(1)$. In the log extrapolation, the common threshold contribution is $(1-\alpha/\widehat\alpha(v_n))\log v_n=o_P(r_n^{-1})$. The change in reciprocal exponent multiplies $h_n+O_P(1)$, hence is negligible at rate $r_n/h_n$. In the log shape, the common term $-\alpha\log v_n$ cancels exactly and the change in reciprocal exponent multiplies a uniformly bounded log survival ratio. The shape difference is thus $o_P(r_n^{-1})$. The two assertions follow jointly from Theorem~\ref{th:quantile}.
\end{proof}

\section{Proof of multiplier inference}
\subsection{Conditional multiplier bands}\label{app:cor:bands}
\begin{proof}
We separate the estimation of the influence functions from the conditional Gaussian convergence and the final transformation to quantile bands. All statements in this proof concern the deterministic reference threshold of Corollary~\ref{cor:bands}.

\paragraph{Step 1. Empirical approximation of the anchor influence.}
Write $\nu_n=r_n^{-2}\sum_i\delta_{(Z_i/(wb_n),\delta_i)}$. The localized VC bound and compact marked convergence give uniform consistency of $\widehat J$ and $\widehat p_*$. The diagonal Hill consistency follows from regular variation and the logarithmic Potter envelope. Fix $0<\eta<\kappa/2$. On an event of probability tending to one, the plug-in exponents belong to $[\kappa-\eta/2,\kappa+\eta/2]$. The mean value theorem, using $x^{\eta/2}|\log x|$ bounded on $(0,1]$, bounds the plug-in difference by $o_P(1)E_\eta$, uniformly in $q$, where $E_\eta=C(1\wedge S^{\kappa-\eta})$ in normalized coordinates. The envelope has bounded empirical squared norm by Potter bounds and truncated moment integration. Thus $\sup_q\nu_n((\widehat\psi(q)-\xi_q)^2)=o_P(1)$.
More explicitly, on the event where the estimated denominators are bounded away from zero, the difference of the reciprocal denominators is bounded by a constant times $\sup_q|\widehat J(q)-J(q)|$. For $0<x\le1$ and $b\in[\kappa-\eta/2,\kappa+\eta/2]$,
\[
 |x^b-x^\kappa|\le |b-\kappa|x^{\kappa-\eta/2}|\log x|
 \le C|b-\kappa|x^{\kappa-\eta}.
\]
The same inequality applies to the power multiplied by the event indicator, since its argument is at most one. Thus the squared empirical error is bounded by $C D_n^2\nu_n(E_\eta^2)$, where $D_n$ is the sum of the three uniform parameter estimation errors (denominator, mark fraction and exponent). Each tends to zero in probability, and the empirical envelope norm is bounded in probability.

\paragraph{Step 2. Conditional control of the replacement error.}
The enlarged class allowing the exponent to vary in this compact interval has polynomial relative covering numbers: for $0<y<1$, the power subgraph is an intersection of inequalities $\log z_j-\log y/b>\log(w_jq_j)$ with exponent $b>0$. The mark and cutoff indicators are VC, and bounded sums and products preserve the covering bound relative to $E_\eta$. The same bound applies to the difference class. Conditional on the observations, the centered Gaussian multiplier metric is bounded by the empirical $L^2(\nu_n)$ metric. The entropy integral over the plug-in difference class, restricted to its $o_P(1)$ empirical radius, tends to zero in probability because $\|E_\eta\|_{\nu_n,2}=O_P(1)$. Hence the conditional expected supremum of the multiplier replacement error is $o_P(1)$.
To make the entropy argument explicit, write $M_n=\|E_\eta\|_{\nu_n,2}$ and let $d_n$ be the empirical $L^2$ distance. For the difference class augmented by zero, its empirical radius $a_n$ tends to zero in probability by Step 1. Conditional centering is an orthogonal projection in the empirical Euclidean space, hence cannot increase distances. The Gaussian entropy inequality therefore bounds the conditional expected supremum by
\[
 C\int_0^{2a_n}\sqrt{\log\{C(1+M_n/t)^V\}}\,dt,
\]
for fixed constants $C,V$ (enlarging them if necessary). For every fixed $M<\infty$, the integral with $M_n$ replaced by $M$ tends to zero as $a_n\to0$. Since $M_n=O_P(1)$, this proves convergence in probability of the bound to zero. Conditional Markov's inequality now gives negligible replacement error in conditional probability.

\paragraph{Step 3. Conditional covariance and tightness.}
For two deterministic influence functions $f,g$, the covariance of their centered multiplier sums with normalization $r_n^{-1}$ is exactly
\[
 K_n(f,g)=\nu_n(fg)-\frac{r_n^2}{n}\nu_n(f)\nu_n(g).
\]
For the anchor class, split $f$ at $S=a$. By Cauchy--Schwarz,
\[
 \frac{r_n^2}{n}\{\nu_n(f\ind\{S\le a\})\}^2
 \le \nu_n(E_\eta^2\ind\{S\le a\}).
\]
The right side tends to zero in probability in the successive limits $n\to\infty$, $a\downarrow0$, by the truncated moment bound. On $S>a$, the envelope is bounded and $\nu_n(S>a)=O_P(1)$ for fixed $a$, so the corresponding centering term is $O_P(r_n^2/n)=o_P(1)$. For the finitely many score functions the same conclusion follows from their support away from zero and the logarithmic tail moment bound. Cross terms are bounded by the geometric mean of the two diagonal centering terms. Uniform empirical product convergence therefore yields $K_n(f,g)\to\nu(fg)$ uniformly over the anchor class and the finite score collection. For estimated score influences the empirical squared replacement error from Theorem~\ref{th:pool} bounds the conditional variance of each multiplier difference; finite-dimensional conditional Markov bounds suffice for these finitely many scores.

Conditional finite-dimensional convergence follows from the Gaussian characteristic function and covariance convergence. To verify tightness, let $d(f,g)^2=\nu((f-g)^2)$. Uniform empirical product convergence implies $\sup_{f,g}|d_n(f,g)^2-d(f,g)^2|=o_P(1)$ on the anchor class. Thus pairs with $d(f,g)\le\delta$ have empirical distance at most $(\delta^2+o_P(1))^{1/2}$. Applying the entropy integral of Step 2 to this increment class, whose polynomial covering bound follows by taking differences of two class members, shows that for every $\epsilon>0$ the conditional probability of an increment exceeding $\epsilon$ tends to zero in probability in the successive limits $n\to\infty$, $\delta\downarrow0$. The limiting metric is totally bounded by the same polynomial entropy bound transferred through empirical distance convergence. This proves joint conditional weak convergence in probability of the anchor process and the scalar pooled score. The use of common multipliers is essential here: the covariance formula retains the cross-products of the two influence functions.

\paragraph{Step 4. Transformation and critical values.}
Uniform consistency of the anchor ratios and consistency of the pooled exponent imply convergence of the coefficients of $L^*$. Also,
\[
 \frac{\log(\widetilde p_n(q)/\varepsilon_n)}{\widehat h_n}
 =1+\frac{\log\widehat F_n(q)}{\widehat h_n}
 \longrightarrow 1
\]
uniformly in probability, because the log ratios are uniformly bounded in probability and $\widehat h_n\to\infty$. The anchor multiplier divided by $\widehat h_n$ is conditionally negligible by tightness. The continuous mapping theorem now gives the asserted joint conditional limit. For either normalized supremum, convergence of its conditional distribution at continuity points and strict increase at the target quantile imply consistency of the conditional quantile: bracket that quantile by two continuity points with distribution values strictly below and above $1-\zeta$. The corresponding conditional distribution values satisfy the same inequalities with probability tending to one. The two-rate sampling theorem with $\lambda=0$ then gives the separate simultaneous coverage probabilities. Exponentiation preserves the inequalities exactly. This argument does not assert joint coverage of the two separately calibrated bands.
\end{proof}

\subsection{Random-threshold multiplier transfer}\label{app:randommult}
\begin{proof}
We compare the random-threshold multiplier process with the deterministic limiting influences on the same observations and with the same Gaussian multipliers. This avoids conditioning on the random threshold as if it were independent of the sample.

\paragraph{Step 1. Uniform empirical replacement.}
Use the notation $v_n=\widehat b_n/b_n$ and $\nu_{n,k}$ of Appendix~\ref{app:prop:randomscore}. For $v\in[1/2,2]$, the localized VC law of large numbers for the risk and marked risk gives, uniformly in $q,v$,
\[
 \nu_{n,k}(W(q)>v)=J(q)v^{-\kappa}+o_P(1),\qquad
 \nu_{n,k}(\Delta(q)\ind\{W(q)>v\})=p_*J(q)v^{-\kappa}+o_P(1).
\]
Indeed both classes are bounded VC classes supported on a fixed rare region, and their mean limits are uniform by compact marked convergence and continuity. The denominators are bounded away from zero with probability tending to one. Hence the estimated risk and mark fraction at $v_n$ converge uniformly to $J(q)$ and $p_*$. The anchor influence with population parameters at threshold $v$ is precisely $\xi_{q,v}$ of Appendix~\ref{app:prop:randomsurface}: the factor $v^{-\kappa}$ in the risk cancels the factor from the normalized powers. The exponent mean-value bound in Appendix~\ref{app:cor:bands}, now with argument $W/v$, gives a uniform empirical squared replacement error $o_P(1)$ relative to $\xi_{q,v_n}$. Its envelope is still $C(1\wedge S^{\kappa-\eta})$ in normalized coordinates, because $v$ is bounded away from zero.

For $|v-1|\le\delta<1/2$, the power difference is bounded by $C\delta\ind\{W>1/2\}$ and the cutoff difference by $C\ind\{1-\delta\le W\le1+\delta\}$. The uniform localized VC law and the continuous radial density imply that the supremum over $q$ of the empirical squared difference has probability limit superior bounded by $C\delta$. Taking first $n\to\infty$ and then $\delta\downarrow0$, and using $v_n\to_P1$, proves
\[
 \sup_q\nu_{n,k}((\widehat\psi(q;v_n)-\xi_{q,1})^2)=o_P(1).
\]
For the finite score collection, Step 4 of Appendix~\ref{app:prop:randomscore} proves the analogous empirical squared replacement. Consistent weights and tight empirical influence norms imply the same for the pooled influence, by the triangle inequality.

\paragraph{Step 2. Conditional stochastic replacement.}
The enlarged anchor class permits $v\in[1/2,2]$ as an additional parameter. Its power subgraphs are intersections of halfspaces in the log coordinates, with intercepts shifted by $\log v$; cutoff and mark classes remain VC. The relative polynomial entropy bound of Appendix~\ref{app:cor:bands} therefore holds with the same type of envelope. Conditional centering is contractive in empirical squared norm. With $a_n=o_P(1)$ the empirical radius of the replacement class and $M_n=O_P(1)$ its envelope norm, the conditional expected supremum is bounded by
\[
 C\int_0^{2a_n}\sqrt{\log\{C(1+M_n/t)^V\}}\,dt=o_P(1).
\]
Conditional Markov's inequality yields uniform negligible anchor replacement. For the finite pooled score the conditional variance is at most its empirical squared replacement norm, so conditional Chebyshev's inequality gives the corresponding scalar conclusion. The deterministic influence multiplier with normalization $\sqrt{k}$ has the limit already proved in Appendix~\ref{app:cor:bands}, since $r_n/\sqrt{k}\to1$. Conditional Slutsky's theorem now gives the joint limit at the random threshold, including the cross-covariance.

\paragraph{Step 3. Quantile transformations and coverage.}
Proposition~\ref{prop:randomsurface} and its proof give uniform consistency of the anchor ratios and $\widehat h_n(v_n)/h_n\to_P1$. The pooled exponent is consistent. Substituting these coefficients in the two multiplier transformations, the same continuous mapping and conditional quantile bracketing arguments as in Appendix~\ref{app:cor:bands} apply. The random-threshold sampling limits are supplied by Proposition~\ref{prop:randomsurface}; the assumption $\lambda=0$ removes their second-order bias. Thus each band has its stated separate simultaneous coverage. No joint coverage assertion follows without joint calibration. The score replacement for infinite and adaptive cutoffs follows from Step 5 of Appendix~\ref{app:prop:randomscore}; no entropy bound for a continuum of unbounded score multipliers is needed because the pooling collection is finite.
\end{proof}


\begin{thebibliography}{99}
\setlength{\itemsep}{2pt}
\bibitem{bmn15} Brahimi, B., Meraghni, D., Necir, A. (2015). Gaussian approximation to the extreme value index estimator of a heavy-tailed distribution under random censoring. \emph{Mathematical Methods of Statistics} 24, 266--279.
\bibitem{bww} Beirlant, J., Worms, J., Worms, R. (2019). Estimation of the extreme value index in a censorship framework: Asymptotic and finite sample behavior. \emph{Journal of Statistical Planning and Inference} 202, 31--56. \href{https://doi.org/10.1016/j.jspi.2019.01.004}{DOI}.
\bibitem{bladt} Bladt, M. (2026). Statistics of multivariate extremes under random censoring. \href{https://arxiv.org/abs/2609.37904}{arXiv:2609.37904}, preprint.
\bibitem{bab} Bladt, M., Albrecher, H., Beirlant, J. (2021). Trimmed extreme value estimators for censored heavy-tailed data. \href{https://arxiv.org/abs/2105.05523}{arXiv:2105.05523}, preprint.
\bibitem{dps} Daouia, A., Padoan, S. A., Stupfler, G. (2024). Optimal weighted pooling for inference about the tail index and extreme quantiles. \emph{Bernoulli} 30(2), 1287--1312. \href{https://doi.org/10.3150/23-BEJ1632}{DOI}.
\bibitem{efg} Einmahl, J. H. J., Fils-Villetard, A., Guillou, A. (2008). Statistics of extremes under random censoring. \emph{Bernoulli} 14(1), 207--227. \href{https://doi.org/10.3150/07-BEJ104}{DOI}.
\bibitem{nfip} Federal Emergency Management Agency (2025). FEMA National Flood Insurance Program Data: NFIP Redacted Claims.zip. DataLumos, ICPSR, V2, 8 February 2025. \href{https://doi.org/10.3886/E218442V2-181882}{DOI}.
\bibitem{lt96} Ledford, A. W., Tawn, J. A. (1996). Statistics for near independence in multivariate extreme values. \emph{Biometrika} 83(1), 169--187. \href{https://doi.org/10.1093/biomet/83.1.169}{DOI}.
\bibitem{lt97} Ledford, A. W., Tawn, J. A. (1997). Modelling dependence within joint tail regions. \emph{Journal of the Royal Statistical Society: Series B} 59(2), 475--499. \href{https://doi.org/10.1111/1467-9868.00080}{DOI}.
\bibitem{mns} Meraghni, D., Necir, A., Soltane, L. (2025). Nelson-Aalen tail product-limit process and extreme value index estimation under random censorship. \emph{Sankhy\={a} A} 87, 526--574. \href{https://doi.org/10.1007/s13171-025-00384-y}{DOI}.
\bibitem{mwe} Murphy-Barltrop, C. J. R., Wadsworth, J. L., Eastoe, E. F. (2023). New estimation methods for extremal bivariate return curves. \emph{Environmetrics} 34, e2797. \href{https://doi.org/10.1002/env.2797}{DOI}.
\bibitem{companion} Necir, A. (2026). Trimmed multivariate tail product-limit processes under random right censoring. Companion preprint, 2026 (public identifier not yet available).
\bibitem{ngm} Necir, A., Guesmia, N. E., Meraghni, D. (2026). Weighted and truncated tail index estimation under random censoring: A unified full-range framework. \href{https://arxiv.org/abs/2605.13650}{arXiv:2605.13650}, preprint.
\bibitem{wt} Wadsworth, J. L., Tawn, J. A. (2013). A new representation for multivariate tail probabilities. \emph{Bernoulli} 19(5B). \href{https://arxiv.org/abs/1312.5442}{arXiv:1312.5442}.
\bibitem{ww} Worms, J., Worms, R. (2014). New estimators of the extreme value index under random right censoring, for heavy-tailed distributions. \emph{Extremes} 17, 337--358. \href{https://doi.org/10.1007/s10687-014-0189-6}{DOI}.
\end{thebibliography}
\end{document}